\documentclass[reqno]{amsart}
\usepackage{amssymb,latexsym,amsmath,amsthm,enumerate}
\usepackage[mathscr]{eucal}
\usepackage{framed,color,graphicx}
\usepackage{mathrsfs,stmaryrd}
\usepackage[all]{xy} 
\usepackage{tikz}
\usetikzlibrary{positioning,hobby}
\usetikzlibrary{decorations.pathreplacing}
\tikzset{%
element/.style={draw, shape=circle, fill=white, inner sep=1.4pt}
}
\tikzset{%
tinyelement/.style={draw, shape=circle, fill=black, inner sep=1pt}
}
\DeclareSymbolFont{bbold}{U}{bbold}{m}{n}
\DeclareSymbolFontAlphabet{\mathbbold}{bbold}

\theoremstyle{plain} 
\newtheorem{thm}{Theorem}[section] 
\newtheorem{lem}[thm]{Lemma}

\newtheorem{pro}[thm]{Proposition}

\newtheorem{obs}[thm]{Observation}

\newtheorem{defn}[thm]{Definition}

\newtheorem{remark}[thm]{Remark}

\newcommand{\un}{\rule{7pt}{0.7pt}}
\newcommand{\largeblacksquare}{\rule{2.5mm}{2.5mm}}

\DeclareMathOperator{\diag}{diag}
\DeclareMathOperator{\str}{struc}

\newcommand{\up}[1]{\textup{#1}}

\newcommand{\CSP}{\operatorname{CSP}}

\newcommand{\bigand}{\operatornamewithlimits{\hbox{\Large$\&$}}}

\begin{document}

\title[The finite basis problem for semirings is hard]{The finite basis problem for semirings is hard}

\author{Marcel Jackson}
\address{Department of Mathematics and Statistics\\ La Trobe University\\ Victoria  3086\\
Australia} \email{M.G.Jackson@latrobe.edu.au}

%\subjclass[2010]{Primary: 68Q17, 20M07; Secondary: 03C05, 08B99, 08C15}
\keywords{Semiring, finite basis problem, \texttt{NP}-hard}

\begin{abstract} 
We present an encoding of directed graphs into additively idempotent semirings in the signature $\{+,\cdot\}$ that is sufficiently tight to translate some  key properties relating to homomorphism properties into analogous problems about varieties of semirings.
One is the finite axiomatisability of digraph homomorphism classes, which translates precisely to the finite axiomatisability of varieties.
As a consequence we find that it is \texttt{NP}-hard within the class of semirings to determine when a finite ai-semiring admits a finite axiomatisation for its identities.
Another is the translation of certain meta-problems for digraph constraint satisfaction problems \up(CSPs\up)\up: the complexity of a digraph CSP is logspace Turing equivalent to the membership problem for the associated semiring variety.  It follows that if \texttt{C} is a complexity class that is closed under logspace Turing reductions and for which it is \texttt{NP}-hard to determine when a digraph CSP is solvable in~\texttt{C}, then it is \texttt{NP}-hard to determine if the membership problem for the variety generated by an input semiring can be solved in~\texttt{C}.
These results hold even when the addition operation is idempotent and the multiplication is $4$-nilpotent: all products of length $4$ are equal.  
\end{abstract}
%\dedicatory{This paper is dedicated to Jorge Almeida and Mikhail Volkov whose}
\maketitle

\section{Introduction, history and preliminaries}
In this paper, we use the notion of an \emph{algebra} in the universal algebraic sense: an algebra ${\bf A}$ is a (nonempty) set $A$ along with a family of operations on $A$ indexed by a \emph{signature} specifying the arity of the operations.  
By an \emph{equation} or an \emph{identity} we mean a universally quantified equality $s\approx t$ between two terms $s,t$ in the signature, with the obvious notion of satisfaction of equations.  
As is common, we reserve $=$ for actual equality, which between terms means they are identical, whereas satisfaction of $s\approx t$ by ${\bf A}$ means only that the (possibly distinct) terms $s$ and $t$ evaluate identically in ${\bf A}$.  
A \emph{variety} of algebras is a class of algebras (of the same signature) definable by some set of equations; equivalently, by a well known theorem of Garrett Birkhoff~\cite{bir}, it is a class of algebras (of the same signature) closed under taking homomorphic images, subalgebras and arbitrary direct products.

The \emph{finite basis problem} for a finite algebra ${\bf A}$ asks whether the equational theory of~${\bf A}$ can be logically derived from a finite subset of those equations.  
When the answer is yes, we say that ${\bf A}$ is \emph{finitely based} (abbreviated to FB) and otherwise say that it is \emph{not finitely based} (NFB).
The finite basis problem distinguishes itself by its frequent extreme difficulty even for individual small instances.  
The reader will recognise the left of the following two tables as the three element group, where associativity, commutativity, the additive $0$ laws and the exponent $3$ law $x+(x+x)\approx 0$ can be easily shown to be a complete equational basis in the signature $\{+,0\}$ (in the sense that all other equations between terms in this signature follow).  
On the right, however, a single change produces a quite exotic algebra, where the finite basis property will almost certainly present significant challenge to the reader (who is not being asked to explore it, only to ponder the challenge):
\[
\begin{tabular}{c|ccc}
$+$&0&1&2\\
\hline
$0$&$0$&$1$&$2$\\
$1$&$1$&$2$&$0$\\
$2$&$2$&$0$&$1$
\end{tabular}\qquad\qquad \begin{tabular}{c|ccc}
$+$&0&1&2\\
\hline
$0$&$0$&$1$&$2$\\
$1$&$1$&$2$&$1$\\
$2$&$2$&$0$&$1$
\end{tabular}
\]
The obvious strategy for the right hand table might be to find some valid equations, and then show that all valid equations follow; but significant peripheral challenges have immediately been encountered.
We know, for example, that in general it can be co-\texttt{NP}-complete to determine which  equations hold, even on a fixed finite algebra (this is true even for many groups and rings and for the $2$-element lattice; see Bloniarz et al.~\cite{BHR}), and we also know that it may be algorithmically undecidable to determine if a given candidate finite set of valid equations actually form a basis (this is true even for the $2$-element group, or the $2$-element Boolean algebra for example; see McNulty~\cite{mcn} and Murski\u{\i}~\cite{mur}).
In fact, the described ``obvious strategy'' only places the finite basis problem in the third level of the arithmetical hierarchy: there exists a finite set of equations $\Sigma$, such that for all valid equations $s\approx t$ there exists a proof of $s\approx t$ from $\Sigma$ in equational logic.  
Nevertheless, it is usually the best starting point.

The finite basis problem has been amongst the most popular topics in a number of algebraic disciplines, both universal algebraically, but also within most fields of algebra in which finite algebras are prevalent: groups, rings, semigroups, semirings and so on.
The concept arguably has its roots in Hilbert's basis theorem~\cite{hil}, but the formulation in the context of equational theory of finite algebras specifically goes to the work of Bernhard Neumann's 1937 paper~\cite{neu}, where it is implicitly asked whether every finite group has a finite basis for its equations.   
A ring theoretic version of Neumann's question is considered by Specht~\cite{spe}, and for linear algebras by
Amitsur and Levitzki~\cite{amilev}.
In 1951, Roger Lyndon~\cite{lyn1} proved that every 2-element algebra of finite signature is FB, but then in 1954 he found a 7-element algebra that is NFB~\cite{lyn2}.  
These results led to a great many further discoveries of NFB examples, as well as increasingly broad universal algebraic finite basis theorems; the most general is by Kearnes, Szendrei and Willard~\cite{KSW, KSW2}.  
We recommend the references of~\cite{KSW}, the survey by Willard~\cite{wil2}, or the book~\cite{ALVII} for other example overviews of some the very expansive literature on this topic.

In the 1990s, a landmark trio of papers by Ralph McKenzie \cite{mck1,mck2,mck3} showed that  the finite basis problem is undecidable, thereby answering negatively an influential question posed by Alfred Tarski; reference \cite[\S7.11]{ALVII} is again a good contemporary source for reading this proof.
McKenzie's results might seem to put algorithmic questions around the finite basis problem to rest, however McKenzie's remarkable constructions are highly complicated encodings of Turing machines, and fall well outside of any structure that might be encountered within ``naturally occurring'' algebraic settings.
Moreover, despite the enormous body of work devoted to the finite basis problem, no computational hardness results for the FB property have been forthcoming within any ``naturally occurring'' classes of finite algebras.
One strong theme contributing to this is that the finite basis problem often has an algorithmically trivial solution: all examples are FB!  
Neumann's original question for groups, for example, was heavily investigated within group theory until its eventual resolution by Oates and Powell~\cite{oatpow} in 1964: all finite groups are FB.  
Similarly all finite rings are FB (Kruse~\cite{kru} and L'vov~\cite{lvo}) and all finite lattices are FB (McKenzie~\cite{mck:lattice}).
(The reader should not confuse the idea of a simple classification with the idea that the proof of such a classification is simple!)

There are however some major exceptions to this theme, with the prominent examples being semigroups and semigroup-related structures (such as involuted semigroups~\cite{kle,ADV}, restriction semigroups~\cite{jon}), semirings~\cite{dol0}, quasigroups~\cite{vaulee} and (nonassociative) linear algebras~\cite{isa}.  
All of these classes can be easily defended as ``naturally occurring'' varieties:  not created primarily for the purpose of finding counterexamples, heavily investigated in their own right for a range of applications and connections outside of the finite basis problem, as well as for general variety-related questions.  
All have at least ad hoc known examples of NFB finite algebras; we gave only sample results in the citations.
The case of semigroup theory is particularly developed, with the finite basis problem (and other intertwined questions) one of the most dominant in the discipline since Peter Perkins' original 1966 discovery~\cite{per} of two NFB finite semigroups.
The survey by Mikhail Volkov~\cite{vol} gives a comprehensive overview up to  2001, with updated versions available on Volkov's webpage contain more literature, but there have been many continued advances.
The finite basis problem for finite additively idempotent semirings has also been heavily explored.  
After a number of examples found through the 2000s, the question has seen an extremely rapid expansion in interest in recent years, with now at least dozens of papers (just three from 2026 are~\cite{RLYC,WWLY,ZLWZ}). 

The case of semigroups carries extra impetus thanks to the so-called Eilenberg-Sch\"{u}tzenberger correspondence between finite semigroup ``pseudovarieties'' and ``varieties'' of regular languages.  When a finite algebra ${\bf A}$ is FB, checking the identities provides a polynomial time (even $\texttt{AC}^0$) algorithm for membership in the pseudovariety of ${\bf A}$, and hence a way of recognising formal languages in the corresponding variety of regular languages.  
A prominent recent instance can be found in Kl\'{\i}ma, Kunc and Pol\'ak~\cite{KKP}, where the complexity of piecewise $k$-testability of languages is classified, with co-\texttt{NP}-completeness of membership obtained in the NFB case.
Libor Pol\'ak~\cite{pol} also showed an analogous correspondence between pseudovarieties of additively idempotent semirings and ``conjunctive varieties'' of regular languages.

In this paper we show that it is \texttt{NP}-hard to recognise the FB property for finite semirings, even under the assumption of the ostensibly strong properties of additive idempotence and multiplicative 4-nilpotence (all products of length $4$ are equal).  
The proof is the culmination of a range of developments over the past 20 years, including various logical explorations in the theory of directed graphs~\cite{jactro,LLT,str}, various achievements in the understanding of constraint satisfaction problem complexity~\cite{bul,chelar,zhu1,zhu2}, and increasing development of combinatorial encodings of such problems into algebra, pioneered in papers such as \cite{jacmck,JRZ,jaczha,jacvol} amongst others.

We also conditional results on the \texttt{NP}-hardness of  meta-problems of deciding the complexity of membership in the variety generated by a finite algebra, showing how to translate meta-problems for deciding the complexity of constraint satisfaction problems to variety problems for semirings.
This result is achieved within the same class of algebras.
We note that similar hardness results (for both the FB property and for the complexity of membership in the generated variety) are given in the recent paper by Ham and Jackson~\cite{hamjac2} within the class of pointed semidiscriminator varieties.  This class, however, is not easily defendable as naturally occurring, except for perhaps the specific case of ``naturally semilattice-ordered Clifford semigroups''.  
The restriction to naturally semilattice-ordered Clifford semigroups does in fact reveal a nontrivial finite basis problem, but the FB property has an easy characterisation: following the general theory developed in \cite{jac:flat} and the work of Ol'Shanski\u{\i}~\cite{ols} a finite algebra is FB if and only if all (multiplicative) subgroups have only abelian Sylow subgroups.
The paper~\cite{hamjac2} also verifies the undecidability of the meta-problem of deciding membership in complexity class $\texttt{AC}^0$, but the verification is based on McKenzie's algebras \cite{mck2}, so again is far from any natural class.

The main results of this paper were first presented at an extended presentation at the Australian Algebra Conference (University of Sunshine Coast) in 2022, then with full proof overview in an invited extended presentation at the Conference on Theoretical and Computational Algebra, in honour of the work of John Meakin, at the University of Aveiro, 2024.  
Recently, a Lean-checked, AI-generated proof of the undecidability of recognising the FB within finite semigroups was posted~\cite{czu}.  
That result easily surpasses the level of hardness presented in this paper, though the semigroups in~\cite{czu} do not carry an obvious addition that will convert them to additively idempotent semirings, and there is not an immediate undecidability consequence for computational hardness of the membership problem.
Because these powerful AI generated results appear to build off the collective works of prior human explorations, it is hoped that the comparatively modest hardness results of the present paper will in turn provide a similar platform for ongoing future work.

\subsection{Paper outline}
The paper begins in Section~\ref{sec:digraph} by developing the necessary basic logical theory of directed graphs and a structure that we call \emph{pargraphs}: directed graphs that have the remnant signs of an outgoing edge or an incoming edge, even if the other end has been lost. 
\emph{Pargraph semirings} are introduced in Section~\ref{sec:pargraphsemiring}, as an unexpectedly simple encoding of the pargraph idea.  
A system of valid laws is used to show that the subdirectly irreducible members of the variety generated by pargraph semirings are again pargraph semirings (Subsection~\ref{subsec:si}).  
Section~\ref{sec:varieties} combines the logical apparatus of Section~\ref{sec:digraph} with the algebraic structure theory of Section~\ref{sec:pargraphsemiring} to extract the final results with the flagship results of the paper given in Theorem~\ref{thm:flagship}.
In Section~\ref{sec:subvarieties} some more careful analysis is given of the subvariety lattices in comparison to the relevant lattices of classes of pargraphs.

\section{Directed Graphs}\label{sec:digraph}
The intention of the main construction is to encode digraph properties into semiring properties, however the algebraic nature of the encoding has several side-effects.  
The semiring axioms limit the ability for direct encoding of directed graphs, as is evident from a recent paper by Gao and Ren~\cite{gaoren}: the encoding requires that vertices have indegree and outdegree at most 1, a significant limitation. 
We instead encode via an intermediary ternary structure.  
Once ternary relations have been introduced and encoded via products of length three, there then emerges the complication of handling products of length two.  
Conceptually, in the language of digraphs, this requires the handling of a notion of partial edges.  In this section we give the necessary definitions and preliminary development of these concepts.

\subsection{Separation properties and homomorphism classes}\label{subsec:sep}
For any digraph $\mathbb{G}$ the class of digraphs mapping homomorphically into $\mathbb{G}$ is sometimes called the \emph{homomorphism class} of $\mathbb{G}$ (see Hell and Ne\v{s}et\v{r}il~\cite{helnes}).  
We denote this class by $\mathsf{H}^\shortrightarrow(\mathbb{G})$ and often write $\mathbb{G}'\to\mathbb{G}$ to denote the statement that there is a homomorphism from $\mathbb{G}'$ to $\mathbb{G}$.  
The computational problem of determining membership of finite digraphs in $\mathsf{H}^\shortrightarrow(\mathbb{G})$ is known as the \emph{constraint satisfaction problem} over $\mathbb{G}$ and has received fervent attention in the literature (and more generally for other relational structures, though there is a logspace reduction from general finite relational structures to the digraph case;~Bul\'{\i}n et al.~\cite{BDJN}).  We use the notation $\CSP(\mathbb{G})$ to denote this computational problem (allowing also for $\mathbb{G}$ to be a general finite relational structure, not just a digraph).  We make use of a number of ideas that have emerged from these developments.  In universal algebraic settings, the homomorphism class of $\mathbb{G}$ is also sometimes known as the \emph{antivariety} of~$\mathbb{G}$; see Gorbunov~\cite{gor} for example.  Explorations of this nature turn out to be closely related to universal Horn classes, quasivarieties and other intermediate classes: these are broader classes, incorporating antivarieties as special cases.  The following separation property asks less than what is required in the usual quasivariety setting.
\begin{defn}
\up({\bf The Separation Property}\up)  Let $\mathscr{K}$ be a class of digraphs.  A digraph $\mathbb{G}$ satisfies the \emph{separation property} with respect to $\mathscr{K}$ if there is at least one homomorphism from $\mathbb{G}$ into a member of $\mathscr{K}$ and for every pair of vertices $u\neq v$ in $\mathbb{G}$ there is a digraph $\mathbb{H}\in \mathscr{K}$ and graph homomorphism $\phi:\mathbb{G}\to\mathbb{H}$ such that $\phi(u)\neq \phi(v)$.  
\end{defn}
The following lemma is part of Jackson's~\cite[Theorem~2.1]{jac:SAT}, though as noted there, (1)$\Leftrightarrow$(3) is Stronkowski's \cite[Proposition 7]{str}.
\begin{lem}\label{lem:RPpreservation}
Let $\mathscr{K}$ be a class of digraphs closed under taking ultraproducts.  The following are equivalent for a digraph $\mathbb{G}$\up:
\begin{enumerate}
\item $\mathbb{G}$ satisfies the separation property with respect to $\mathscr{K}$\up;
\item $\mathbb{G}$ is a subgraph of a direct product of a nonempty set of members of $\mathscr{K}$\up;
\item $\mathbb{G}$ satisfies those universal Horn sentences of $\mathscr{K}$ in which the only allowed non-negated atomic disjuncts are equalities.
\end{enumerate}
\end{lem}
Following Stronkowski~\cite{str} we use the notation $\mathsf{R}$ to denote the class operator of taking not-necessarily induced subgraphs (in the general setting of \cite{str} it stands for \emph{reduction} in the edge set), though we refer simply to \emph{subgraphs} (using \emph{induced subgraph} to denote the model-theoretic substructure).  
As usual we let $\mathsf{P}^+$ denote direct products over non-empty sets of structures.  
When $\mathscr{K}$ is a finite set of finite digraphs (or if it is a single finite digraph $\mathbb{G}$) then the ultraproduct closure of $\mathscr{K}$ lies within the isomorphism closure of $\mathscr{K}$ and then Lemma~\ref{lem:RPpreservation} implies that $\mathsf{RP}^+(\mathscr{K})$ is the class defined by the universal Horn sentences of $\mathscr{K}$ in which the only allowed non-negated atomic formul{\ae} involve equality.

A digraph $\mathbb{G}$ will be called \emph{replete} if the antivariety of $\mathbb{G}$ coincides with~$\mathsf{RP}^+(\mathbb{G})$.  
Equivalently: $\mathbb{G}$ is replete if the existence of a homomorphism into $\mathbb{G}$ always implies the separation property relative to $\mathbb{G}$.  This can be extended to classes $\mathscr{K}$ of digraphs, if the existence of a homomorphism into a member of $\mathscr{K}$ implies the separation property with respect to $\mathscr{K}$.
Jackson and Trotta \cite[\S4]{jactro} show how to associate a homomorphism-equivalent replete structure with any relational structure of finite signature (in particular see Lemma 6 there).  
The approach described \cite{jactro} achieves an even stronger separation property than what is described above, and in the present setting there is a much simpler construction.
We let $\mathbb{U}_2$ denote the universal binary relation on $\{0,1\}$: it has symmetric edge relation and two loops.
\begin{lem}
For any digraph $\mathbb{G}$ the digraph $\mathbb{U}_2\times\mathbb{G}$ is homomorphism equivalent to~$\mathbb{G}$ and is replete.  This may be expressed as $\mathsf{H}^\shortrightarrow(\mathbb{G})=\mathsf{H}^\shortrightarrow(\mathbb{U}_2\times \mathbb{G})=\mathsf{RP}^+(\mathbb{U}_2\times \mathbb{G})$.
\end{lem}
\begin{proof}
The property $\mathsf{H}^\shortrightarrow(\mathbb{G})=\mathsf{H}^\shortrightarrow(\mathbb{U}_2\times \mathbb{G})$  is trivial, while $\mathsf{RP}^+(\mathbb{U}_2\times \mathbb{G})\subseteq \mathsf{H}^\shortrightarrow(\mathbb{U}_2\times \mathbb{G})$ is trivial, because a subgraph of a nonzero power of a graph always admits a homomorphism into the graph (any projection will do).  So assume that $\mathbb{D}$ maps homomorphically into $\mathbb{G}$ via $\phi:\mathbb{D}\to\mathbb{G}$.  Then for any  vertex $u$ of $\mathbb{D}$ define $\phi_{u}:\mathbb{D}\to \mathbb{U}_2\times \mathbb{G}$ by 
\[
\phi_{u}(x)=
\begin{cases}
(0,\phi(x))&\text{ if }x\neq u\\
(1,\phi(x))&\text{ of }x = u
\end{cases}
\]
This is a homomorphism witnessing separation of $u$ from every other vertex.  As $u$ was arbitrary, the separation property holds and $\mathbb{D}\in \mathsf{RP}^+(\mathbb{U}_2\times \mathbb{G})$.
\end{proof}

This construction of $\mathbb{U}_2\times\mathbb{G}$ from $\mathbb{G}$ may be performed in logspace, and even as a first order reduction, provided only that two elements can be defined.  The usual way to manage this is by way of an assumed order on the vertices, as is standard in complexity theoretic contexts (for example, the elements, lexicographically ordered).  

\subsection{Pargraphs}\label{subsec:pargraph}  Our translation from digraphs to semilattice ordered semigroups turns out to capture something slightly more structured than intended: in short, we are forced to manage the situation where a vertex is lost from an edge, leaving a half edge.  In this section we develop the basic notation and concepts that will be needed to handle these ``partial'' digraphs, noting that as they are only small extensions of digraph-theoretic concepts they mostly follow very easily.  

By a \emph{pargraph} we mean a $4$-tuple $\mathbb{P}=\langle V_\mathbb{P}; E_\mathbb{P},L_\mathbb{P}, R_\mathbb{P}\rangle$ where $\langle V_\mathbb{P}; E_\mathbb{P}\rangle$ is a digraph, and $L_\mathbb{P}$ and $R_\mathbb{P}$ are unary relations satisfying the following implication (which can alternatively be written as a pair of  quasiequations):
 \begin{equation}
E(x,y)\Rightarrow (Lx\And Ry).\tag{$\dagger$}\label{eq:inout}
\end{equation}
For notational convenience we have written $E(x,y)$ for $(x,y)\in E$ and $Lx$ and $Ry$ for $x\in L$ and $y\in R$.  We usually drop the subscript $\mathbb{P}$ from $V,E,L,R$ when the context is clear.  
The intended interpretation of $L$ and $R$ is that $Lx$ means that there \emph{was} an edge in which $x$ appears as the left (that is, first coordinate) entry, and dually for $Ry$ with respect to the right (that is, second) coordinate.  
Due to this, we often use the notation  $(x,\un)$ in place of $Lx$ and $(\un,y)$ in place of $Ry$.  
Members of $L\cup R$ will be called \emph{half edges} with \emph{left half edges} referring to elements of~$L$, and \emph{right half edges} to elements of~$R$.  When there is an edge $(x,y)$ in $E$, then it will be called a \emph{witnessing edge} for $(x,\un)$  and also for $(\un,y)$ (which will exist because of the property~\eqref{eq:inout}), but we also allow unwitnessed instances of $(x,\un)$ and $(\un,y)$.  
We may think of this as a situation where the witnessing edge has been lost (such as in moving to a subgraph by erasing an edge). 
  
We will say that a pargraph is \emph{total} if every member of $L$ and every member of~$R$ has a witnessing edge.  Every digraph $\mathbb{D}$ can be considered as a total pargraph~$\mathbb{D}_\diamond$ by simply letting $L$ be the set of vertices with nonzero outdegree and $R$ be the set of vertices with nonzero indegree; and obviously, every total pargraph is of this form.

Pargraphs that are not total can be created from total ones by taking subgraphs, subject to maintaining satisfaction of the law \eqref{eq:inout}.  
More precisely, a \emph{subgraph} of a pargraph $\mathbb{P}=\langle V_\mathbb{P}; E_\mathbb{P},L_\mathbb{P}, R_\mathbb{P}\rangle$ is a pargraph $\langle V_\mathbb{Q};E_\mathbb{Q},L_\mathbb{Q},R_\mathbb{Q}\rangle=:\mathbb{Q}$ where $V_\mathbb{Q}\subseteq V_\mathbb{P}$, $E_\mathbb{Q}\subseteq E_\mathbb{P}$, $L_\mathbb{Q}\subseteq L_\mathbb{P}$ and $R_\mathbb{Q}\subseteq R_\mathbb{P}$.  
Preservation of \eqref{eq:inout} is implicit because we asserted that $\mathbb{Q}$ is a pargraph.  
\begin{remark}
The technicality on preserving~\eqref{eq:inout} for subgraphs of pargraphs matches a similar technicality for the conventional graph-theoretic subgraph \up(in the somewhat common setting where graphs are treated model-theoretically as a digraphs with symmetric edge relation\up), where we can lose edges only up to preservation of the symmetric edge relation property
\[
E(x,y)\rightarrow E(y,x).
\]
Our primary objects are digraphs and pargraphs, rather than graphs, so we allow the loss of a directed edge $(u,v)$ while keeping $(v,u)$, but do require~\eqref{eq:inout} to be maintained.
\end{remark}
For any pargraph $\mathbb{P}$ we may also create a larger pargraph that is total and for which $\mathbb{P}$ is a subgraph: simply add vertices and edges to create witnesses for all unwitnessed members of $L$ and $R$.  
There is not necessarily a unique way to do this, but the most general is to add a new vertex for every unwitnessed half edge.
\begin{defn}\label{defn:freecompletion}
Let $\mathbb{P}=\langle V;E,L,R\rangle$ be a pargraph, and let $U_L$ and $U_{R}$ denote the set of unwitnessed members of $L$ and $R$ respectively.  
Then the \emph{free completion} of $\mathbb{P}$ is the total pargraph obtained by adjoining to $V$ a new disjoint copy $U_L':=\{u_L\mid u\in U_L\}$ of the vertices in $U_L$ and $U_R':=\{u_R\mid u\in U_R\}$ of the vertices in $U_{R}$, the new edges $(u,u_L)$ for each $u\in U_L$ and $(u_R,u)$ for each $u\in U_R$, and including all of $U_R'$ in $L$ and $U_{L}'$ in $R$, as required by the law \eqref{eq:inout}.
\end{defn}
The reader might notice the similarity between the free completion and the usual way to expand relational structures to include a new relation that is primitive-positive defined from existing relations.  The relations $L$ and $R$ are introduced to model the solution set to $\exists v\ E(u,v)$ (with $u$ a free variable) and $\exists u\ E(u,v)$ (with $v$ a free variable), respectively, in a digraph.  In this context the following easy lemma is a well known property of pp-definable relations and constructions; the proof is omitted.
\begin{lem}\label{lem:freecompletion}
Let $\mathbb{P}$ and $\mathbb{Q}$ be pargraphs with $\mathbb{Q}$ total.  
Let $\mathbb{P}^+$ be the free completion of $\mathbb{P}$.  Then every homomorphism from $\mathbb{P}$ to $\mathbb{Q}$ extends to homomorphism from $\mathbb{P}^+$ to $\mathbb{Q}$.
\end{lem}

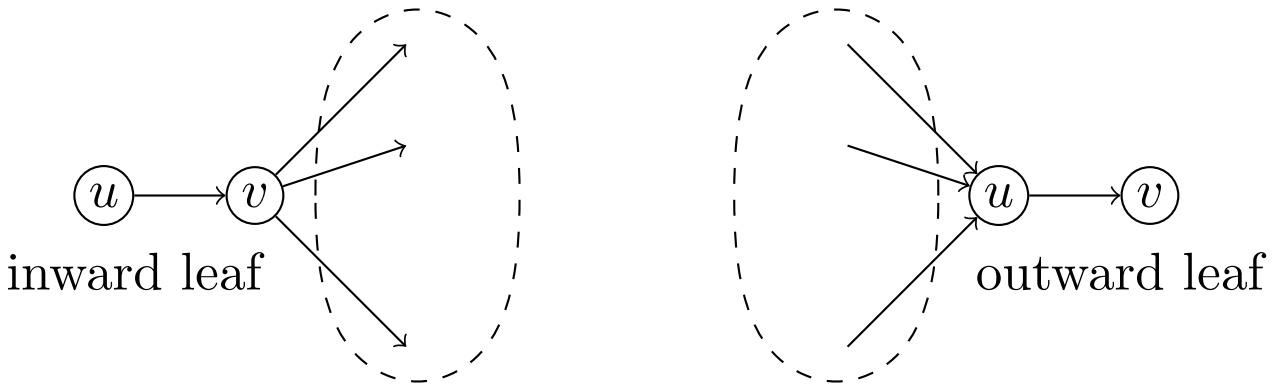
\begin{figure}\centering
\begin{tikzpicture}
\node [element] (u) at (0,0) {$u$};
\node [element] (v) at (1,0) {$v$};
\draw (u) [->] to (v);
\draw (v) [->] to (2,1);
\draw (v) [->] to (2,0.33);
\draw (v) [->] to (2,-1);
\path[draw, dashed, use Hobby shortcut, closed=true]%, opacity = 0.2,fill = pink]
(1.4,0) .. (1.9,1.2) .. (2.25,1.2) .. (2.75,0) .. (2.25,-1.2) .. (1.9,-1.2);
\node at (0.2,-0.5) {inward leaf};
\end{tikzpicture}\qquad\qquad 
\begin{tikzpicture}
\node [element] (u) at (0,0) {$v$};
\node [element] (v) at (-1,0) {$u$};
\draw (u) [<-] to (v);
\draw (v) [<-] to (-2,1);
\draw (v) [<-] to (-2,0.33);
\draw (v) [<-] to (-2,-1);
\path[draw, dashed, use Hobby shortcut, closed=true]%, opacity = 0.2,fill = pink]
(-1.4,0) .. (-1.9,1.2) .. (-2.25,1.2) .. (-2.75,0) .. (-2.25,-1.2) .. (-1.9,-1.2);
\node at (-0.2,-0.5) {outward leaf};
\end{tikzpicture}
\caption{A schematic of an inward leaf and an outward leaf with the dashed region denoting the rest of the digraph.  The case where $(u,v)$ is an isolated edge gives both an inward and outward edge, but is treated slightly differently in the proof.}\label{fig:leaf}
\end{figure}

There is a companion concept to the free completion, which for any total pargraph $\mathbb{P}$ returns a smallest pargraph whose free completion is $\mathbb{P}$; this will be called the \emph{full leaf deletion} in Definition~\ref{defn:fullleaf}, but we first need to introduce some terminology.
\begin{defn}
Let $\mathbb{P}$ be a pargraph.  An \emph{inward leaf} is an edge $(u,v)\in E_\mathbb{P}$  such that $(u,v)$ is the only edge involving $u$, there is no right half edge at $u$, and with  $u\neq v$ and $v$ of indegree $1$.  
An \emph{outward leaf} is defined dually: an edge $(u,v)$ such that $(u,v)$ is the only edge involving $v$, there is no left half edge at $v$, and with $u\neq v$ and $u$ of outdegree $1$.  
\end{defn}
A schematic of an inward leaf and an outward leaf is shown in Figure~\ref{fig:leaf}. The free completion of a pargraph creates outward leaf for every unwitnessed $u\in L$, and inward leaf for every unwitnessed $v\in R$.   
\begin{defn}\label{defn:fullleaf}
For a pargraph $\mathbb{P}$, let $\operatorname{Leaf}_{\shortrightarrow}:=\{(u_1,u'_1),\dots,(u_n,u'_n)\}$ be a set of outward leaves and $\operatorname{Leaf}_{\shortleftarrow}:=\{(v'_1,v_1),\dots,(v'_m,v_m)\}$ a set of inward leaves such that 
\[
\{u'_1,\dots,u_n'\}\cap\{v_1,\dots,v_m\}=\{u_1,\dots,u_n\}\cap\{v_1',\dots,v_m'\}=\varnothing.
\]  
We define the pargraph $\mathbb{P}_{\operatorname{Leaf}_\shortrightarrow,\operatorname{Leaf}_\shortleftarrow}$ as the subgraph of $\mathbb{P}$ obtained by removing all of the vertices in $\{u'_1,\dots,u_n'\}\cup\{v_1',\dots,v_m'\}$ and any associated edges.  We refer to this as a \emph{leaf deletion}, and in the case that $\operatorname{Leaf}_{\shortrightarrow}$ contains all outward leaves and $\operatorname{Leaf}_{\shortleftarrow}$ all inward leaves, it is called the \emph{full leaf deletion}; if there are isolated edges, then we also allow the full leaf deletion to include the case where one endpoint of each isolated edge is deleted \up(but not both\up).
\end{defn}
Note that a proper leaf deletion (that is, when $n+m>0$ in the definition) always produces a nontotal pargraph because none of the vertices $\{u_1,\dots,u_n\}$ were removed from $L$, yet each has no outgoing edges after the edge removals; dually for the vertices $\{v_1,\dots,v_m\}$ with respect to $R$.   
Notice also that the technical condition $\{u'_1,\dots,u_n'\}\cap\{v_1,\dots,v_m\}=\{u_1,\dots,u_n\}\cap\{v_1',\dots,v_m'\}=\varnothing$ could only fail in the case where $\mathbb{P}$ contains an isolated edge: an edge $(u,v)$ where neither $u$ nor $v$ are contained in any other edge (in any position). 
The condition asks that this edge is included in at most one of $\operatorname{Leaf}_{\shortrightarrow}$ and $\operatorname{Leaf}_{\shortleftarrow}$.  
In the algebraic encoding of pargraphs, the leaf deletion of the first vertex of an isolated edge, will be indistinguishable from the leaf deletion of the second vertex, so that the apparent choice here is later lost.  This also collapses the nondeterministic nature of the full leaf deletion definition in the case where isolated edges are present.

The following lemma is just a variant of Lemma~\ref{lem:freecompletion}.
\begin{lem}\label{lem:leafdeletion}
Let $\mathbb{D}$ be a total pargraph and $\mathbb{P}$ be a pargraph with $\operatorname{Leaf}_{\shortrightarrow}$ and $\operatorname{Leaf}_{\shortleftarrow}$ some outward and inward leaves in $\mathbb{P}$, respectively.  Then every homomorphism from $\mathbb{P}_{\operatorname{Leaf}_\shortrightarrow,\operatorname{Leaf}_\shortleftarrow}$ to $\mathbb{D}$ extends to a homomorphism from $\mathbb{P}$ to $\mathbb{D}$.
\end{lem}
\begin{proof}
If $(u,u')\in \operatorname{Leaf}_{\shortrightarrow}$ and $\phi$ is a homomorphism from $\mathbb{P}_{\operatorname{Leaf}_\shortrightarrow,\operatorname{Leaf}_\shortleftarrow}$ to $\mathbb{D}$, then as $Lu$ has been preserved, $\phi(u)\in L_\mathbb{D}$.  As $\mathbb{D}$ is total, there is a vertex $w$ with $(\phi(u),w)\in E_\mathbb{D}$.  Then $\phi$ can be extended to $u'$ by  $\phi:u'\mapsto w$.  As $(u,u')$ is a leaf, there are no further edges (nor left half edges) associated with $u'$, so that the extension of $\phi$ to $u'$ is a homomorphism.
\end{proof}

\begin{lem}\label{lem:digraphtopargraph}
Let $\mathbb{D}$ be a finite replete digraph and $\mathbb{D}_\diamond$ the corresponding total pargraph.  
The following are equivalent for a pargraph $\mathbb{P}$\up:
\begin{enumerate}
\item $\mathbb{P}$ lies in $\mathsf{RP}^+(\mathbb{D}_\diamond)$\up;
\item The free completion $\mathbb{P}^+$ lies in $\mathsf{RP}^+(\mathbb{D}_\diamond)$\up;
\item The underlying digraph of the free completion $\mathbb{P}^+$ lies in $\mathsf{H}^\shortrightarrow(\mathbb{D})$.
\end{enumerate}
\end{lem}
\begin{proof}
If (1) holds, then there is at least one homomorphism from $\mathbb{P}$ to $\mathbb{D}_\diamond$, and then by Lemma~\ref{lem:freecompletion}, at least one homomorphism from $\mathbb{P}^+$ to $\mathbb{D}_\diamond$.  By restricting to the edge relation, there is at least one homomorphism from the underlying digraph of $\mathbb{P}^+$ to $\mathbb{D}$, giving (3).  
If (3) holds, then as $\mathbb{D}$ is replete, we have that the underlying digraph of $\mathbb{P}^+$ lies in $\mathsf{RP}^+(\mathbb{D})$.  
As $\mathbb{P}^+$ and $\mathbb{D}_\diamond$ are total pargraphs, all digraph homomorphisms are pargraph homomorphisms, so (2) holds.
If (2) holds then (1) holds, because $\mathbb{P}$ can be obtained as a leaf deletion from $\mathbb{P}^+$.  Leaf deletions are subpargraphs, and any $\mathsf{RP}^+$-class is closed under taking induced subpargraphs, so~(1) holds.
\end{proof}

\subsection{Syntax and semantics}
In finite relational signatures there is a particularly tight relationship between quasiequations and structures, and while these are well known and easy to prove, we gather them here for the  reader unfamiliar with them, and also to develop some extra properties that emerge in the particular context of pargraphs and their relationship with digraphs.

We are considering universally quantified sentences of the form $\left(\&_{1\leq i\leq n}\alpha_i\right)\rightarrow \alpha_0$, where for $1\leq i\leq n$, each $\alpha_i$ is an atomic formula and $\alpha_0$ is either an atomic formula or empty (which we take to mean universally false).  
An empty conjunction in the premise can be interpreted as universally true (which asserts that $\alpha_0$ is true).
As observed in \cite{jactro} (see paragraphs prior to Lemma~2 there) there is no loss of generality in assuming that none of the $\alpha_i$ for $1\leq i\leq n$ are equalities; we assume from this point on that this is the case, though note that it remains allowed to have $\alpha_0$ an equality.  
The \emph{positive diagram} of a finite relational structure $\mathbb{P}$ (here, a pargraph) provides an easy bridge between structures and the premise of a quasiequation:
\[
\diag(\mathbb{P}):=\left(\bigand_{(u,v)\in E_\mathbb{P}}E(u,v)\right)\And \left(\bigand_{u\in L_\mathbb{P}}Lu\right)\And \left(\bigand_{u\in R_\mathbb{P}}Ru\right).
\]
Note that as we will be assuming the law \eqref{eq:inout} throughout, there is no loss of generality in excluding all  conjuncts of the form $Lu$ and $Ru$ if there is a witnessing edge in~$E$; in particular when $\mathbb{P}$ is a total pargraph, then the positive diagram of $\mathbb{P}$ can be taken to be the positive diagram of the underlying digraph. 

Conversely, given an equality-free conjunction of atomic formul{\ae} $\&_{1\leq i\leq n}\alpha_i$ in the language $\{E,L,R\}$ of pargraphs and with variables amongst some finite set~$X$, 
we may associate a structure $\mathbb{P}=\str_X(\&_{1\leq i\leq n}\alpha_i)$ 
that is a pargraph whose vertices are the variables in $X$, and where $E_\mathbb{P}$, $L_\mathbb{P}$ and $R_\mathbb{P}$ are defined as follows.  We declare $(u,v)$ an edge in $E_\mathbb{P}$ if $E(u,v)\in \{\alpha_i\mid 1\leq i\leq n\}$; define $L_\mathbb{P}$ 
as the set of all variables $u$ for which $Lu\in\{\alpha_i\mid 1\leq i\leq n\}$ 
as well as any remaining $u$ for which there exists $v$ for which $E(u,v)$ is in $\{\alpha_i\mid 1\leq i\leq n\}$; the relation $R_\mathbb{P}$ is defined dually to $L_\mathbb{P}$.  Variables in $X$ that do not appear within the formula are isolated points in this construction.
For pargraphs without isolated vertices, it is trivial to see that $\diag$ and $\str$ are mutually inverse operators (where the subscript to $\str$ is the vertex set), and we can use this to extend the notion of leaf deletion to formulas:
for an equality free conjunction of atomic formul{\ae} in the language of pargraphs, $\&_{1\leq i\leq n}\alpha_i$, we apply the leaf deletion construction to $\str_X(\&_{1\leq i\leq n}\alpha_i)$ (with $X$ equal to the variables appearing in $\&_{1\leq i\leq n}\alpha_i$), then return to a formula by way of $\diag$.  
This will also be called the \emph{leaf deletion} of the formula $\&_{1\leq i\leq n}\alpha_i$ (and \emph{full leaf deletion}, if all leaves have their vertex deleted).  
We can extend this also to formul{\ae} such as $\neg(\&_{1\leq i\leq n}\alpha_i)$ and $(\&_{1\leq i\leq n}\alpha_i)\rightarrow \alpha_0$, where $\alpha_0$ is an equality $u\approx v$, provided that we set the variables $X$ to be all of the variables appearing in $(\&_{1\leq i\leq n}\alpha_i)\rightarrow \alpha_0$ (not just in the premise) and avoid leaf deletions that remove $u$ or $v$.   
The following  lemma is crucial though trivial, as the definition of the homomorphism property coincides with the definition of satisfying $\diag(\mathbb{P})$.

\begin{lem}\label{lem:diagram}
Let $V_\mathbb{P}$ be the set of vertices of a finite pargraph $\mathbb{P}$ \up(or variables depending on context\up) and let  $\mathbb{Q}$ be an arbitrary pargraph.  
A function $\phi:V_\mathbb{P}\to V_\mathbb{Q}$ is a homomorphism from $\mathbb{P}\to \mathbb{Q}$ if and only if $\phi$ yields satisfaction of $\diag(\mathbb{P})$.
\end{lem}

Recall from Lemma~\ref{lem:RPpreservation} that every $\mathsf{RP}^+\mathsf{P}_u$-class of digraphs can be axiomatised by quasiequations of the form $\&_{1\leq i\leq n}\alpha_i\rightarrow \alpha_0$ where $\alpha_0$ is either empty or an equality.   
The case where we only need $\alpha_0=\varnothing$ corresponds to the case of $\mathsf{RP}^+\mathsf{P}_u(\mathscr{K})$, where~$\mathscr{K}$ is a replete class.  The next lemma follows immediately from Lemma~\ref{lem:diagram}.
\begin{lem}\label{lem:syntaxsemantics}
Let $\&_{1\leq i\leq n}\alpha_i\rightarrow \alpha_0$ be a quasiequation in the language of pargraphs and in variables $X$, where $n\geq 1$ and $\alpha_0$ is either empty or an equality $u\approx v$.  
The following hold for any class of pargraphs $\mathscr{K}$\up:
\begin{enumerate}
\item \up(For $\alpha_0=\varnothing$.\up{)} $\mathscr{K}\models \&_{1\leq i\leq n}\alpha_i\rightarrow \alpha_0$ if and only if  there is no homomorphism from $\str_X(\&_{1\leq i\leq n}\alpha_i)$ into any member of $\mathscr{K}$\up;
\item \up(For $\alpha_0=u\approx v$.\up{)} $\mathscr{K}\models \&_{1\leq i\leq n}\alpha_i\rightarrow \alpha_0$ if and only if every homomorphism $\phi$ from $\str_X(\&_{1\leq i\leq n}\alpha_i)$ into any member of $\mathscr{K}$ has $\phi(u)=\phi(v)$.
\end{enumerate} 
\end{lem}
\subsection{Isolated features}
Recall that by an \emph{isolated edge} in a digraph, we mean an edge $(u,v)$ for which $u$ and $v$ are not contained in any other edges.  
We can extend this to pargraphs by asking that $u$ and $v$ are also not contained in any other half edges, beyond the two forced by $E(u,v)$ (that is, $Lu$ and $Rv$).
We also need \emph{isolated half edges}, meaning a half edge $Lv$ or $Rv$ where $v$ is involved in no other half edges, no full edges, and \emph{isolated points}.  
Isolated edges will play a role in understanding the axiomatisation of varieties generated by total pargraphs.  
Isolated half edges and isolated points create two different kinds of ambiguity in the pargraph construction so need extra care.

For a pargraph $\mathbb{P}$, 
 let $\mathbb{P}^{\shortrightarrow\cdot}$ denote the pargraph resulting from adjoining a new vertex $v$ and half edge $Rv$, and $\mathbb{P}^{\cdot\shortrightarrow}$ the dual construction adding vertex $u$ and half edge $Lu$. 
 We also use $\mathbb{P}^{\cdot}$ to denote the result of adding an isolated vertex, not involved in any edge or half edge.  
 We also let $\mathbb{P}^\circ$ denote the result of removing all isolated half edges and isolated points from $\mathbb{P}$; even if pargraphs are nonempty, we allow the possibility that the $\circ$ operator returns an empty object (not a pargraph), which will occur exactly when $\mathbb{P}$ consists of a disjoint union of isolated half edges and vertices.

\begin{lem}\label{lem:noloosehalfedge}
Let $\mathbb{P}$ be a pargraph.  Then precisely one of the following is true\up:
\begin{enumerate}
\item $\mathbb{P}$ satisfies $Lx\And Ly\Rightarrow x\approx y$\up;
\item $\mathbb{Q}\in \mathsf{RP}^+\mathsf{P}_u(\mathbb{P})\Leftrightarrow \mathbb{Q}^{\cdot\shortrightarrow}\in  \mathsf{RP}^+\mathsf{P}_u(\mathbb{P})$.
\end{enumerate}
A dual statement holds for right half edges.
\end{lem}
\begin{proof}
The two properties are mutually exclusive because the first asserts that there is at most one left half edge for pargraphs in $\mathsf{RP}^+\mathsf{P}_u(\mathbb{P})$, while the second allows arbitrary proliferation of isolated left half edges.
If $\mathbb{P}$ fails property (1), there are (at least) two vertices $u\neq v$ involved in left half edges: $Lu$, $Lv$.  
If $\mathbb{Q}\in \mathsf{RP}^+\mathsf{P}_u(\mathbb{P})$ then $\mathbb{Q}$ satisfies the separation property with respect to $\mathsf{P}_u(\mathbb{P})$, all of which must also fail property (1) by {\L}os' theorem, and we extend the names $u,v$ for two such failures in each case. 
Let $w$ denote the vertex in the adjoined isolated half edge in $\mathbb{Q}^{\cdot\shortrightarrow}$.  
Every homomorphism $\phi:\mathbb{Q}\to\mathbb{P}'\in \mathsf{P}_u(\mathbb{P})$ can be extended to $w$ in two ways: one by mapping $w$ to $u$, another by mapping $w$ to $v$.  
Then $\mathbb{Q}^{\cdot\shortrightarrow}$ also satisfies the separation property with respect to $\mathsf{P}_u(\mathbb{P})$, so lies in $\mathsf{RP}^+\mathsf{P}_u(\mathbb{P})$.
\end{proof}

The proof of the next result is very similar and so is omitted.
\begin{lem}\label{lem:noloosepoint}
Let $\mathbb{P}$ be a pargraph.  Then precisely one of the following is true\up:
\begin{enumerate}
\item $\mathbb{P}$ satisfies $x\approx y$\up;
\item $\mathbb{Q}\in \mathsf{RP}^+\mathsf{P}_u(\mathbb{P})\Leftrightarrow \mathbb{Q}^{\cdot}\in  \mathsf{RP}^+\mathsf{P}_u(\mathbb{P})$.
\end{enumerate}
\end{lem}
\begin{remark}
The second item of Lemmas \ref{lem:noloosehalfedge} and \ref{lem:noloosepoint} also hold for a class~$\mathscr{K}$ of pargraphs if every member of $\mathsf{RP}^{+}\mathsf{P}_u(\mathscr{K})$ has the separation property with respect to those members of $\mathsf{P}_u(\mathscr{K})$ that fail the first item.
\end{remark}

We say that a pargraph $\mathbb{P}$ is an \emph{obstruction} for a $\mathsf{RP}^+\mathsf{P}_{\rm u}$-class $\mathscr{K}$ if it fails the separation property with respect to $\mathscr{K}$.  
In view of Lemma~\ref{lem:RPpreservation}, and the fact that $\mathsf{RP}^+\mathsf{P}_{\rm u}(\mathscr{K})=\mathscr{K}$, being an obstruction is the same as simply not being a member of~$\mathscr{K}$, however in general we will be viewing a smaller list of obstructions than simply all obstructions.
First observe that as every structure embeds into an ultraproduct of its finitely generated substructures (and~$\mathscr{K}$ is ultraproduct-closed), an infinite pargraph $\mathbb{P}$ is an obstruction for~$\mathscr{K}$ if and only if it has a finite sub-pargraph that is an obstruction.  
Because of this we will focus on finite obstructions only.  
Assume that $\mathbb{P}$ is a finite obstruction for $\mathscr{K}$ due to having no homomorphisms into any member of $\mathscr{K}$.  
Then $\mathbb{P}$ \emph{obstructs} a pargraph $\mathbb{Q}$ provided that $\mathbb{P}\rightarrow\mathbb{Q}$.  
Now assume that $\mathbb{P}$ is an obstruction due to every homomorphism into a member of $\mathscr{K}$ identifying some specific pair of vertices $u\neq v$.  
Then we also say that $\mathbb{P}$ obstructs $\mathbb{Q}$ if there is a homomorphism $\mathbb{P}\to\mathbb{Q}$ that separates $u$ from $v$.  In either case it is easy to see that $\mathbb{Q}$ is also an obstruction for $\mathscr{K}$.
A set of obstructions $\mathscr{O}$ (each finite) for $\mathscr{K}$ will be said to be a \emph{complete list of obstructions} if every obstruction for $\mathscr{K}$ is obstructed by a member of $\mathscr{O}$.
A \emph{critical obstruction} is an obstruction whose proper subgraphs (or proper sub-pargraphs) are not obstructions.  Every finite obstruction contains a subgraph that is a critical obstruction, so a complete list of obstructions for $\mathscr{K}$ can always be taken as critical obstructions, each finite.

\begin{lem}\label{lem:noisolated}
Let $\mathscr{K}$ be a nonempty class of pargraphs with each $\mathbb{P}\in\mathscr{K}$ satisfying $|L_\mathbb{P}|,|R_\mathbb{P}|\geq 2$. 
Then every pargraph outside $\mathsf{RP}^{+}\mathsf{P}_u(\mathscr{K})$ has a finite obstructing subpargraph with no isolated points or isolated half-edges. 
If the members of $\mathscr{K}$ also satisfy $|L_\mathbb{P}\cap R_\mathbb{P}|\geq 2$, this subpargraph contains a full edge.
\end{lem}
\begin{proof}
There is no loss of generality in assuming $\mathscr{K}$ is ultraproduct closed, as the assumptions on its members are first order properties, so extend to ultraproducts. Then $\mathsf{RP}^{+}\mathsf{P}_u(\mathscr{K})=\mathsf{RP}^+(\mathscr{K})$ and we can consider separation properties with respect to members of $\mathscr{K}$.
Let $\mathbb{O}$ be a finite obstruction for some $\mathbb{Q}\notin \mathsf{RP}^{+}(\mathscr{K})$.  
The object $\mathbb{O}^\circ$ (removing isolated half edges and vertices) cannot be empty, as otherwise $\mathbb{O}$ is a disjoint union of isolated half edges and isolated points, and the conditions $|L_\mathbb{P}|,|R_\mathbb{P}|\geq 2$ on any member of $\mathscr{K}$ would easily enable satisfaction of the separation conditions with respect to $\mathbb{P}$.
So $\mathbb{O}^\circ$ is a pargraph, and is still an obstruction for $\mathsf{RP}^{+}(\mathscr{K})$ (and for $\mathbb{Q}$), because if it were in $\mathsf{RP}^{+}(\mathscr{K})$, then repeated applications of Lemmas~\ref{lem:noloosehalfedge} or~\ref{lem:noloosepoint} would reconstitute $\mathbb{O}$ as a member of $\mathsf{RP}^{+}(\mathscr{K})$.  
For the second statement, observe that if $\mathbb{O}$ has no edges, then it can be separated into the sub-pargraph of a member $\mathbb{P}\in\mathscr{K}$ on any two vertices in  $L_\mathbb{P}\cap R_\mathbb{P}$, contradicting  its status as an obstruction.
\end{proof}
The next lemma shows that the assumptions of Lemma~\ref{lem:noisolated} are necessary to obtain examples that have no finite axiomatisation for their quasiequations.
\begin{lem}\label{lem:HFB}
Let $\mathscr{K}$ be a class of pargraphs where $|L_\mathbb{P}|\leq 1$ holds throughout or $|R_\mathbb{P}|\leq 1$ holds throughout. 
Then every critical obstruction for $\mathsf{RP}^{+}\mathsf{P}_u(\mathscr{K})$ is of size at most $3$.  
It follows that $\mathsf{RP}^{+}\mathsf{P}_u(\mathscr{K})$ has a finite axiomatisation by quasiequations with empty or equality conclusions, and only finitely many sub-$\mathsf{RP}^{+}\mathsf{P}_u$-classes.
\end{lem}
\begin{proof}
Up to symmetry, assume that $|R|\leq 1$ throughout $\mathscr{K}$, and then also in
$\mathscr{C}:=\mathsf{RP}^{+}\mathsf{P}_u(\mathscr{K})$.

If a pargraph $\mathbb{Q}$ has two distinct $R$-vertices, its restriction to those two vertices is already an obstruction. 
So suppose that $|R_\mathbb{Q}|\leq 1$ and $\mathbb{Q}\notin \mathsf{RP}^{+}\mathsf{P}_u(\mathscr{K})$.
We identify a subpargraph on at most $3$ vertices as follows. 
If $|R_\mathbb{Q}|=0$ then~$\mathbb{Q}$ consists of isolated points and isolated left half edges, and~$\mathbb{Q}$ satisfies the separation property with respect to the subpargraph on up to two vertices, prioritising $L$-vertices: either up two isolated left half edges (if they exist in~$\mathbb{Q}$) or to an isolated vertex and an isolated left half edge (if only one such exists in~$\mathbb{Q}$), or otherwise two isolated vertices (if there are no isolated left half edges).  
As~$\mathbb{Q}$ is an obstruction for $\mathsf{RP}^{+}\mathsf{P}_u(\mathscr{K})$, it follows that the subpargraph identified is also, and obstructs $\mathbb{Q}$.

If $|R_\mathbb{Q}|=1$, let $r$ denote the vertex involved in the right half edge.
In this case, any full edge must finish at $r$ and all other vertices are either isolated points, vertices in isolated left half edges, or the sources of a full edge finishing at $r$.
Select 2 of each of these types (or fewer in the case that $\mathbb{Q}$ contains fewer: select all of them in that case).  
This creates a subpargraph $\mathbb{Q}_0$ of at most $7$ vertices into which $\mathbb{Q}$ satisfies the separation property.  
However it can be easily reduced to size $3$: if $r$ is the only non-isolated vertex of $\mathbb{Q}_0$,
then $\mathbb{Q}_0$ already has at most three vertices.
Otherwise, delete all isolated points. 
At least two vertices remain, so Lemma~\ref{lem:noloosepoint}, applied with the remaining subpargraph as generator, gives $\mathsf{RP}^{+}$-equivalence (rename it as $\mathbb{Q}_0$).
Next, if $\mathbb{Q}_0$ contains more than one left half edge (including those associated with full edges), then any isolated left edges can be removed using Lemma~\ref{lem:noloosehalfedge}, provided at least two remain.

The finite axiomatisation claim for $\mathsf{RP}^{+}\mathsf{P}_u(\mathscr{K})$ is equivalent to bounding the critical obstructions, and because this bound extends to  sub-$\mathsf{RP}^{+}\mathsf{P}_u$-classes, there are only finitely many (determined by which of the finitely many $\leq 3$-element obstructions apply), all also finitely axiomatisable.
\end{proof}
\subsection{From digraphs to pargraphs}
We can now verify that the pargraph construction provides a clean translation of some key properties of digraphs.

We will say that a  quasiequation in the language of pargraphs is \emph{clean} if every variable of the quasiequation occurs in an edge conjunct of the premise or occurs in both an $L$-conjunct and an $R$-conjunct of the premise (this corresponds to the no isolated half edge, and no isolated vertex condition of Lemma~\ref{lem:noisolated}).  
By Lemma~\ref{lem:syntaxsemantics}, the $\mathsf{RP}^+\mathsf{P}_{\rm u}$-class of a pargraph with $|L|,|R|\geq 2$ has an axiomatisation by clean quasiequations.  
Closure of a finite system of quasiequations under identification of variables produces a finite system of quasiequations; in terms of obstructions, this corresponds to closing a set of obstructions under quotients, with the case of obstruction via the forced identification of two vertices $u\neq v$ requiring quotients that separate $u$ from $v$. 

\begin{thm}\label{thm:hardness}
Let $\mathscr{K}$ be a replete nonempty class of digraphs, and $\mathscr{K}_\diamond$ be the corresponding class of total pargraphs.  Let 
$\texttt{C}$ be any complexity class of decision problems that is closed under logspace Turing reductions.
\begin{enumerate}
\item $\mathsf{H}^\shortrightarrow \mathsf{P}_{\rm u}(\mathscr{K})$ is finitely axiomatisable if and only if $\mathsf{RP}^+\mathsf{P}_{\rm u}(\mathscr{K})$ is finitely axiomatisable.
	\item  $\mathsf{RP}^+\mathsf{P}_{\rm u}(\mathscr{K})$ is finitely axiomatisable if and only if $\mathsf{RP}^+\mathsf{P}_{\rm u}(\mathscr{K}_\diamond)$ is finitely axiomatisable.  
	\item The problem of deciding membership of finite digraphs in $\mathsf{RP}^+\mathsf{P}_{\rm u}(\mathscr{K})$ is in the complexity class~$\texttt{C}$ if and only if the problem of deciding membership of finite pargraphs in $\mathsf{RP}^+\mathsf{P}_{\rm u}(\mathscr{K}_\diamond)$ is in $\texttt{C}$.
\end{enumerate}
\end{thm}
\begin{proof}
(1). We first verify that $\mathsf{P}_{\rm u}(\mathscr{K})$ is replete if $\mathscr{K}$ is: once that is verified the result is immediate from the definition of replete, as the two classes coincide.
Observe that the finite substructures of $\mathsf{P}_{\rm u}(\mathscr{K})$ are substructures of members of~$\mathscr{K}$.
Now let~$\mathbb{D}$ admit a homomorphism in a member of $\mathsf{P}_{\rm u}(\mathscr{K})$, and let $u\neq v$ be distinct elements of $\mathbb{D}$.  
For each finite substructure of $\mathbb{D}$ containing $u,v$, there is a homomorphism separating $u,v$ into a finite substructure of a member of $\mathsf{P}_{\rm u}(\mathscr{K})$, which is in turn a substructure of a member of $\mathscr{K}$.  
The digraph $\mathbb{D}$ embeds canonically into an ultraproduct of its finite substructures containing $u,v$, and the individual separating homomorphisms for $u,v$ extend to a homomorphism of this ultraproduct into an ultraproduct of members of $\mathscr{K}$ that separate the copy of $u$ and $v$.  
Restricting this homomorphism to $\mathbb{D}$ provides the desired separating homomorphism for $u\neq v$ from $\mathbb{D}$ into a member of $\mathsf{P}_{\rm u}(\mathscr{K})$.

(2).  Finite axiomatisability of  $\mathsf{RP}^+\mathsf{P}_{\rm u}(\mathscr{K})$ is equivalent to the existence of a finite bound on the size of the critical obstructions for $\mathsf{RP}^+\mathsf{P}_{\rm u}(\mathscr{K})$.  
Assume that $k$ bounds the size of a critical obstruction for $\mathsf{RP}^+\mathsf{P}_{\rm u}(\mathscr{K})$.  
Let $\mathbb{P}$ be an obstruction for $\mathsf{RP}^+\mathsf{P}_{\rm u}(\mathscr{K}_\diamond)$, and observe that the free completion $\mathbb{P}^+$ of $\mathbb{P}$ is also an obstruction.  
Let $\mathbb{D}$ be the underlying digraph of $\mathbb{P}^+$, which is therefore an obstruction for $\mathsf{RP}^+\mathsf{P}_{\rm u}(\mathscr{K})$.  
Hence there is a critical subgraph $\mathbb{F}$ of $\mathbb{D}$ of size at most $k$. 
Then $\mathbb{F}_\diamond$ is a subpargraph and obstruction for $\mathbb{P}^+$.
Any vertices in $\mathbb{F}_\diamond$ that lie outside of $\mathbb{P}$ must be leaves, due to $\mathbb{P}^+$ being the free completion of $\mathbb{P}$.
Let $\mathbb{Q}$ be the corresponding leaf deletion of $\mathbb{F}_\diamond$.  This is an obstruction for $\mathbb{P}$, because any map from it into a member of $\mathsf{P}_u(\mathscr{K}_\diamond)$ extends to a homomorphism from $\mathbb{F}_\diamond$, due to $\mathsf{P}_u(\mathscr{K}_\diamond)$ consisting of total pargraphs.

Now assume that $k$ bounds the size of the critical pargraph obstructions for $\mathsf{RP}^+\mathsf{P}_{\rm u}(\mathscr{K}_\diamond)$.
Let $\mathbb{D}$ be a digraph obstruction and choose a pargraph obstruction $\mathbb{Q}$ on at most $k$ vertices inside $\mathbb{D}_\diamond$. 
Consider the subgraph $\mathbb{H}$ of $\mathbb{D}$ consisting of the vertices and full edges of $\mathbb{Q}$, and one witnessing edge from $\mathbb{D}$ for each left or right half-edge of $\mathbb{Q}$. 
Then $\mathbb{H}$ has at most $3k$ vertices, and as $\mathbb{Q}$ obstructs $\mathbb{H}_\diamond$, it follows that $\mathbb{H}_\diamond$ is an obstruction, so that $\mathbb{H}$ is a digraph obstruction.  So the number $3k$ bounds the size of the critical digraph obstructions for $\mathsf{RP}^+\mathsf{P}_{\rm u}(\mathscr{K})$.

(3). The reduction from $\mathsf{RP}^+\mathsf{P}_{\rm u}(\mathscr{K})$ to $\mathsf{RP}^+\mathsf{P}_{\rm u}(\mathscr{K}_\diamond)$ is trivial, as it is only required to define the unary relations $L$ and $R$ to make a total pargraph from an input digraph.
In the reverse direction, given a finite pargraph~$\mathbb{P}$, we have~$\mathbb{P}\in \mathsf{RP}^+\mathsf{P}_{\rm u}(\mathscr{K}_\diamond)$ if and only if the free completion of~$\mathbb{P}$ is in $\mathsf{RP}^+\mathsf{P}_{\rm u}(\mathscr{K}_\diamond)$, if and only if the underlying digraph is in $\mathsf{RP}^+\mathsf{P}_{\rm u}(\mathscr{K})$.  
The construction of the free completion can be performed in logspace.
\end{proof} 

\begin{thm}\label{thm:mainpargraph}
\begin{enumerate}
\item The following problem is \texttt{NP}-hard\up: given a finite pargraph $\mathbb{P}$, does $\mathsf{RP}^+\mathsf{P}_{\rm u}(\mathbb{P})$ have a finite axiomatisation\up?
\item Let $\texttt{C}$ be a complexity class closed under logspace Turing reductions.  If it is \texttt{NP}-hard to determine if $\CSP(\mathbb{D})$ is solvable in $\texttt{C}$ for finite digraphs $\mathbb{D}$, then the following problem is also \texttt{NP}-hard\up: given a finite pargraph $\mathbb{P}$, is the membership problem for finite pargraphs in $\mathsf{RP}^+\mathsf{P}_{\rm u}(\mathbb{P})$ solvable in $\texttt{C}$\,\up?
\end{enumerate}
These results hold under the assumption that $\mathbb{P}$ has $|L_\mathbb{P}|,|R_\mathbb{P}|\geq 2$ and $|L_\mathbb{P}\cap R_\mathbb{P}|\geq 2$.
\end{thm}
\begin{proof}
Both cases are by reduction from the digraph case.  Let $\mathbb{D}$ be a finite digraph and recall that $\mathsf{H}^\shortrightarrow(\mathbb{D})=\mathsf{RP}^+(\mathbb{U}_2\times \mathbb{D})$.  

(1). From Larose, Loten and Tardif \cite[Theorem~6.1]{LLT}, the problem of determining if $\mathsf{H}^\shortrightarrow(\mathbb{D})$ is finitely axiomatisable is \texttt{NP}-complete.
Technically that result is stated for first order definability amongst finite structures, however the contribution of \cite{LLT} is to classify the property of $\mathsf{H}^\shortrightarrow(\mathbb{D})$ having only finitely many minimal obstructions (which is finite axiomatisability by Lemma~\ref{lem:syntaxsemantics}), with the definability amongst finite structures then following by the work of Atserias~\cite{ats}.  
It follows from Theorem~\ref{thm:hardness} part (1) and (2) that the problem of determining if $\mathsf{RP}^+((\mathbb{U}_2\times \mathbb{D})_\diamond)$ is finitely axiomatisable is \texttt{NP}-hard.  
This completes the proof of part (1).

For part (2), observe that Lemma~\ref{lem:digraphtopargraph} shows that deciding membership of finite pargraphs in $\mathsf{RP}^+((\mathbb{U}_2\times \mathbb{D})_\diamond)$ is equivalent to deciding membership of finite digraphs in $\mathsf{H}^\shortrightarrow(\mathbb{D})$: simply take the free completion of the input pargraph $\mathbb{C}$ and consider it as a digraph.  
So the result holds provided that it is \texttt{NP}-hard to determine if the membership problem for finite digraphs in $\mathsf{H}^\shortrightarrow(\mathbb{D})$ is in \texttt{C}.
%This is established by Chen and Larose~\cite[Corollary 6.9]{chelar} and the Bulatov-Zhuk Theorem~\cite{bul,zhu1,zhu2} confirming that that the condition in \cite[Corollary 6.9]{chelar} characterises when the membership problem for finite digraphs in $\mathsf{H}^\shortrightarrow(\mathbb{D})$ is solvable in \texttt{P}.

In both cases the pargraph $\mathbb{P}:= (\mathbb{U}_2\times \mathbb{D})_\diamond$ has $|L_\mathbb{P}|,|R_\mathbb{P}|\geq 2$.
The are only two homomorphism classes of digraphs that will lead to failure of $|L_\mathbb{P}\cap R_\mathbb{P}|\geq 2$: when  $\mathbb{D}$ has no edges at all (equivalent to an isolated point or two a pair of points), or when $\mathbb{D}$ is homomorphically equivalent to a single isolated edge. 
These can be mapped in an ad hoc fashion but a finite list of identifiable exceptions has no impact on \texttt{NP}-hardness anyway.
\end{proof}
\begin{remark}\label{rem:ChenLarose}
A result by Chen and Larose~\cite[Corollary 6.9]{chelar}, combined with the Bulatov-Zhuk Theorem~\cite{bul,zhu1,zhu2} shows that it is \texttt{NP}-hard, given a finite relational structure $\mathbb{A}$, to determine if $\CSP(\mathbb{A})$ is solvable in the complexity class $\texttt{P}$ \up(subject to $\texttt{P}\neq\texttt{NP}$\up).  
The proof uses relational structures with a variable number of fundamental binary relations, so does not immediately give the corresponding result for digraphs.  
An adjustment to this proof that uses a fixed number of relations is possible and will be presented elsewhere. 
The translation to digraphs of Bul\'{\i}n, Delic, Jackson and Niven~\cite{BDJN} can then be invoked\up: it produces, in logspace, a translation of the relational structure $\mathbb{A}$ to a digraph $\mathbb{D}_\mathbb{A}$ for which $\CSP(\mathbb{A})$ and $\CSP(\mathbb{D}_\mathbb{A})$ are logspace equivalent, thereby showing that it is \texttt{NP}-hard to determine if $\CSP(\mathbb{D})$ is solvable in the complexity class $\texttt{P}$ for digraphs~$\mathbb{D}$.
\end{remark}
\section{Pargraph semirings}\label{sec:pargraphsemiring}
We now describe how to construct a flat semiring $S_\mathbb{P}$ from any pargraph $\mathbb{P}=\langle V_\mathbb{P};E_\mathbb{P},L_\mathbb{P},R_\mathbb{P}\rangle$.   
Aside from the top element  $\infty$, the set of elements of $S_\mathbb{P}$ are the disjoint union of: 
\begin{enumerate} 
\item the vertex set $V_\mathbb{P}$;
\item the edge set $E_\mathbb{P}$;
\item the left half edge set $\{(u,\un)\mid u\in L_\mathbb{P}\}$;
\item the right half edge set $\{(\un,v)\mid v\in R_\mathbb{P}\}$;
\item the singleton set containing a new element $(\un,\un)$; this is added only in the case that $E_\mathbb{P}\cup L_\mathbb{P}\cup R_\mathbb{P}$ is nonempty.
\end{enumerate}
Note that in $S_\mathbb{P}$, we have turned instances of relations ($E$, $L$ and $R$) into elements of the semiring.  
The addition operation in $S_\mathbb{P}$ is determined by $S_\mathbb{P}$ being flat with top element $\infty$:
\[
x+y:=\begin{cases}
x&\text{ if }x=y\\
\infty&\text{ if }x\neq y.
\end{cases}
\]
 All products in $S_\mathbb{P}$ equal $\infty$ except for the following:
\begin{itemize}
\item For $(u,v)\in E_\mathbb{P}$ we have $u\cdot (u,v)=(\un,v)$ and $(u,v)\cdot v=(u,\un)$, noting that $(\un,v)$ and $(u,\un)$ are elements of $S_\mathbb{P}$ due to the satisfaction by~$\mathbb{P}$ of implication~\eqref{eq:inout};
\item For $u\in L_\mathbb{P}$ we let $u\cdot (u,\un)=(\un,\un)$ and for $v\in R_\mathbb{P}$ we let $(\un,v)\cdot v=(\un,\un)$.
\end{itemize}
Thus all products equal $\infty$ except for those between a vertex element $v$ and a bracketed element (an edge or half edge), and only when the symbol adjacent to~$v$ inside the bracket is again $v$ (in this case the matching vertices ``cancel out'').  
Associativity of multiplication is very easily verified, as it is trivial that the only products of length $3$ (under any bracketing) that are not equal to infinity are those of the form $u\cdot (u,v)\cdot v$, and all equal $(\un,\un)$.

For distributivity of multiplication over addition it suffices by~\cite[Lemma~2.2]{JRZ} to check the so-called ``$0$-cancellative laws'': $xy\approx xz\neq \infty\Rightarrow y\approx z$ and its dual.  
By symmetry it suffices to consider just one case. 
Suppose that $x,y,z$ are elements with $xy=xz\neq \infty$.  
If $xy=xz=(\un,\un)$ then either: $x\in V$ and both $y$ and $z$ equal $(x,\un)$; or $x=(\un,y)$ and $y=z$.  In either case we have $y=z$.
If $xy=xz=(u,\un)$ for some $u\in L$, then $x$ must be an edge $(u,v)$ (for some $v$) and both $y$ and $z$ must be $v$.  
Similarly, if $xy=xz=(\un,v)$ for some $v$, then $x$ is a vertex element and $y$ and $z$ must be the edge $(x,v)$. 
Again $y=z$ in every case.  
The only other non-$\infty$ elements are vertex elements $u$ or edge elements $(u,v)$, but such elements do not arise by way of a nontrivial multiplication.  
Thus $S_\mathbb{P}$ is 0-cancellative and therefore is an ai-semiring when given the described addition. 

We extend this notation to $S_\mathbb{D}$, where $\mathbb{D}$ is a digraph, by first converting $\mathbb{D}$ to a total pargraph.

If~$\mathbb{P}$ is a pargraph without isolated vertices and with at least one half edge, then all non-$\infty$ elements divide $(\un,\un)$ multiplicatively and $S_\mathbb{P}$ is subdirectly irreducible.  
When $\mathbb{P}$ has no half edges (and therefore no edges), then $S_\mathbb{P}$ is a subdirect power of the pargraph semiring formed over the one point half-edge-free pargraph (a single point, no edges nor half edges).  
More generally, if $\mathbb{P}$ contains isolated vertices as well as some half or full edges, then $S_\mathbb{P}$ is a subdirect product of copies of the pargraph semiring over a single half-edge-free point with the pargraph semiring of the induced subgraph of $\mathbb{P}$ consisting of those components avoiding the isolated points.
%These easy observations form the $(2)\Rightarrow(1)$ direction of the following result.  The reverse direction is more challenging and the proof is the main focus of the next section.

%\begin{thm}\label{thm:pargraphsemiring}
%Let $\mathscr{K}$ be a nonempty class of pargraphs, and $\mathscr{S}_\mathscr{K}$ the class of pargraph semirings formed from $\mathscr{K}$.  The following are equivalent\up:
%\begin{enumerate}
%\item $S$ is a subdirectly irreducible member of $\mathsf{HSP}(\mathscr{S}_\mathscr{K})$\up;
%\item $S$ is isomorphic to a pargraph semiring $S_\mathbb{P}$, where $\mathbb{P}\in \mathsf{RP}^+\mathsf{P}_{\rm u}(\mathscr{K})$ and is either a single isolated point or contains no isolated points.
%\end{enumerate}
%\end{thm}
The variety generated by pargraph semirings will be found to have a tight relationship with the $\mathsf{RP}^+$-class of pargraphs, but there are some anomalies that create challenge.  %line 672
First, there are non-isomorphic pargraphs that have isomorphic pargraph semirings; second, isolated points are not captured by subdirectly irreducible pargraph semirings; third there is some flexibility at the level of varieties of pargraph semirings in the addition of isolated half edges.
%Luckily, the impact of these anomalies can be understood precisely.

\begin{figure}
\begin{tikzpicture}

\node [element] (u) at (0,0) {$u$};
\draw [->] (u)  -- node[below]{\footnotesize $(u,\un)$} (1,0);
\draw [->] (-1,0)  to node[below]{\footnotesize $(\un,u)$} (u);

\node [element] (v) at (3.5,0.65) {$v$};
\draw [->] (v)  -- node[below]{\footnotesize $(v,\un)$} (4.5,0.65);

\node [element] (w) at (4.5,-0.65) {$w$};
\draw [<-] (w)  -- node[below]{\footnotesize $(\un,w)$} (3.5,-0.65);
\end{tikzpicture}
\caption{On the left is a two-way half edge configuration corresponding to a vertex of classification (P4) and two half edges of classification~(P5).  On the right are two isolated half-edges (classification (P7)).  The half edges have been labelled to aid explanation, but are determined entirely by the name of their one vertex, so labels are not necessary in general.}\label{fig:twoway}
\end{figure}
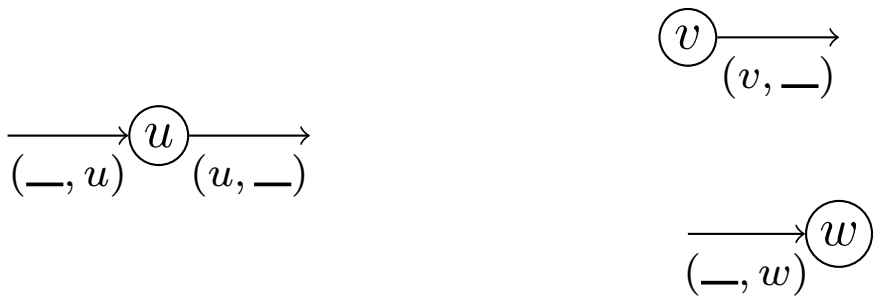

The very simple definition of $S_\mathbb{P}$ enables us to construct $\mathbb{P}$ from abstract algebraic properties, provided $\mathbb{P}$ has no isolated vertices and at least one half edge; with one small ambiguity.  
All non-$\infty$ elements are of one of the following five forms: vertices, edges, left half edges, right half edges and $(\un,\un)$.  
All non-$\infty$ elements multiplicatively divide $(\un,\un)$, and using this we can abstractly classify the elements into seven possible kinds.
\begin{enumerate}
\item[(P1)] Edge elements: those elements $b$ for which there are $a,c$ with $abc=(\un,\un)$, or equivalently, for which $abc\neq\infty$.  If $abc=(\un,\un)$, then never do there exist $a',c'$ with $ba'c'\neq\infty$ or $a'c'b\neq\infty$, and if $a'bc'\neq\infty$ then $a'=a$ and $c'=c$.
\item[(P2)] Vertex elements, for vertices involved in edges.  These are elements appearing in the first or third position of a product $abc=(\un,\un)$, or equivalently $abc\neq \infty$.  If $a$ is such an element, then never do there exist $b',c'$ such that $b'ac'\neq\infty$.
\item[(P3)] If $abc\neq\infty$, then elements $ab$ and $bc$ are right and left half edges respectively, and every such half edge that arises from an edge in the pargraph is of this form.
\item[(P4)] Vertex elements, for vertices not involved in any edge, but appearing within both a left and a right half edge.  These are elements $a$ for which there is a $b$ and $c$ where $ab=ca=(\un,\un)$.  For such an element,  not lying in an edge ensures that never are there $b,c$ with $abc\neq\infty$ or $bca\neq\infty$.  The vertex $u$ in the left side of Figure~\ref{fig:twoway} is an example.
\item[(P5)] Half edge elements not arising from an edge, but whose vertex is involved in another half edge, but not any edge.  
This is the complementary case to the previous item: elements $b$ (or $c$) for which there is an $a$ and $c$ (or $b$, respectively) such that $ab=ca=(\un,\un)$, but $b$ (or $c$, respectively) does not arise as a product of a vertex element and an edge element, and $a$ is not involved in any non-$\infty$ product of length $3$.  
The two half edges on the left side of Figure~\ref{fig:twoway} are examples.
\item[(P6)] Half edge elements not arising from an edge, but whose vertex is involved in a full edge.  
In the left half edge case, these are elements $b$ not arising as a product and for which there is an element $a$ and elements $c,d$ such that $ab=cda=(\un,\un)$.  
This is because if a left half edge $(u,\un)$ does not arise from any edge, then $u$ does not form the first vertex of any edge.  
So if $u$ is involved in at least one edge, then it must be as a second vertex, such as $(v,u)$, and then both $v\cdot (v,u)\cdot u=(\un,\un)$ and $u\cdot (u,\un)=(\un,\un)$.  
The right half edge case is dual.
\item[(P7)] There is no way to abstractly distinguish the following two kinds of element, though they are distinguishable from the other six kinds (P1)--(P6):
\begin{itemize}
\item Vertex elements involved in exactly one half edge (either left or right) but no full edge.
\item Half edges, whose vertex is involved in no other half edge.
\end{itemize}
These are elements $a,b$ for which $ab=(\un,\un)$, but for which neither is involved in any other non-$\infty$ product.  In the concrete pargraph semiring $S_\mathbb{P}$, these might arise via $v\cdot (v,\un)$, where $v$ is involved in no further half edges, or as $(\un,w)\cdot w$, where $w$ is involved in no other half edges, but the two cases are indistinguishable up to isomorphism of $S_\mathbb{P}$ (but not of $\mathbb{P}$); examples are shown on the right side of Figure~\ref{fig:twoway}.
\end{enumerate}
Aside from the ambiguity in (P7), it is clear that the pargraph $\mathbb{P}$ may be reconstructed up to isomorphism from the abstract properties (P1)--(P7).  In the case of elements falling into classification (P7), there is a choice as to which elements we take as a vertex and which we take as a half edge.
\begin{remark}\label{rem:exception}
There are subdirectly irreducible subsemirings of pargraph semirings that are not pargraph semirings, but are nevertheless isomorphic to pargraph semirings.  As an example, consider the pargraph semiring built from the 2-vertex pargraph consisting of a single edge $(u,v)$ and its associated half edges.  Then the subsemiring on the elements $\{u,(u,v),(\un,v),\infty\}$ is not a pargraph semiring as it lacks the element $(\un,\un)$, despite the existence of an edge.  However it is isomorphic to the pargraph semiring on elements $\{u,(u,\un),(\un,\un),\infty\}$ and also to that on $\{(\un,v),v,(\un,\un),\infty\}$.  As another example, the subsemiring on $\{(\un,\un),\infty\}$ is not a pargraph semiring, but is isomorphic to the pargraph semiring formed from the 1-vertex pargraph with empty edge and half-edge sets \up(for example, to the subsemiring on $\{u,\infty\}$\up). 
\end{remark}

\section{The variety of pargraph semirings}
In this section we list a finite set $\Delta$ of axioms that hold on $S_\mathbb{P}$, for any pargraph~$\mathbb{P}$, and then show that all subdirectly irreducible members in the variety defined by $\Delta$ are (isomorphic to) pargraph semirings.  
\subsection{The axiom set $\Delta$} The additively idempotent semiring laws will be assumed throughout.
As observed in \cite[Lemma~2.1]{JRZ}, the following laws hold on any flat semiring in signature $\{+,\cdot\}$, and moreover all subdirectly irreducible models are flat:
\[
x_1ux_2 + y_1uy_2 + y_1vy_2 \approx  x_1vx_2 + y_1uy_2 + y_1vy_2
\]
where each of the variables $x_1,x_2,y_1,y_2$ is possibly empty (this is really just a refinement of \cite[Theorem 3.1(3)]{jac:flat}).  These will be referred to as the \emph{flat semiring laws}.  

Now we consider some basic laws that hold on any $S_\mathbb{P}$.  For a semiring term $t$ we use the notation $t\approx \infty$ to denote the laws $t+x\approx t$ and $t\cdot x\approx x\cdot t\approx t$, where $x$ is a variable not appearing in $t$.  In the following, for a variable $x$, the expressions $s(x)$ and $t(x)$ denote any product of length $3$ that involves~$x$; it will suffice to choose~$s(x)$ from the set $\{xx_1x_2,x_1xx_2,x_1x_2x\}$ and $t(x)$ from $\{xy_1y_2,y_1xy_2,y_1y_2x\}$ in the following laws, so that in essence we are listing a finite set of laws.  We also let $s'(x)$ and $t'(x)$ be the same except that we allow the possibility of some of the variables $x_1,x_2,y_1,y_2$ to be empty.
\begin{align}
x_1x_2x_3x_4\approx \infty\qquad&\text{($4$-nilpotence)}\label{eq:4nil}\\
xyz+yx'z'\approx \infty\text{ and }xyz+x'z'y\approx \infty\qquad&\text{(Left-Right Laws)}\label{eq:lr}\\
xy+yz+x'yz'\approx xy+yz+x'x\approx  xy+yz+zz'\approx \infty\qquad&\text{(Position Laws)}\label{eq:position}\\
xyz+x'yz'+s'(x)\approx xyz+x'yz'+s'(x')\qquad&\text{(Exchange Laws)}\label{eq:exchange1}\\
xyz+x'yz'+s'(z)\approx xyz+x'yz'+s'(z')\qquad&\text{(Exchange Laws)}\label{eq:exchange2}\\
%xyz+x'yz'\approx xyz'+x'yz \qquad&\text{(Exchange Laws)}\label{eq:exchange3}\\%a consequence of idempotence and the other exchange laws
xy+x'yz\approx yz+xyz'\approx x+xy\approx y+xy\approx  \infty\qquad&\text{(Length Laws)}\label{eq:len1}\\
%y+xy\approx x+xy\approx \infty\qquad&\text{(Length Laws)}\label{eq:len2}\\%incorporated within previous laws
%x+xyz\approx y+xyz\approx z+xyz\approx \infty\qquad&\text{(Length Laws)}\label{eq:len3}\\ %consequences of previous
s(x)+t(z)+xz\approx \infty\qquad&\text{(Length Laws)}\label{eq:len4}
\end{align}
The axioms $\Delta$ consist of the additively idempotent semiring laws, along with the flat semiring laws and the laws \eqref{eq:4nil}--\eqref{eq:len4}. 
\begin{lem}\label{lem:pargraphDelta}
For any pargraph $\mathbb{P}$, the semiring $S_\mathbb{P}$ satisfies $\Delta$.
\end{lem}
\begin{proof}
These are all very easy checks, so we give just a small sample rather than a complete check.  For the Left-Right Law~\eqref{eq:lr}, $xyz+yx'z'\approx \infty$ (law~\eqref{eq:lr}), if $xyz$ is a non-$\infty$ product in $S_\mathbb{P}$, then there is an edge $(u,v)\in E$ and $x=u$, $y=(u,v)$, $z=v$.  Then regardless of the value of $x'$ and $z'$ the product $yx'z'$ is $\infty$.  

For the first Exchange Law~\eqref{eq:exchange1}, $xyz+x'yz'+s'(x)\approx xyz+x'yz'+s'(x')$, observe that the terms $xyz+x'yz'$ are on both sides of the equation, so that both sides are equal if $xyz+x'yz'$ takes the value $\infty$.  
If $xyz+x'yz'$ takes a non-$\infty$ value then both $xyz$ and $x'yz'$ must equal to $(\un,\un)$  and $y$ is an edge $(u,v)$, with $x=x'=u$ and $z=z'=v$.  Then $s'(x)$ has the same value as $s'(x')$, and similarly for the second exchange law with respect to $z$ and $z'$.  

For the first part of the Length Law~\eqref{eq:len1}, $xy+x'yz\approx \infty$, if $x'yz$ is a non-$\infty$ product in $S_\mathbb{P}$ then again $y$ must be an edge $(u,v)$.  Then  the value $xy$ if either $\infty$ or $(\un,v)$, making the same $xy+x'yz$ equal to $\infty$.  

For the final Length Law~\eqref{eq:len4}, if $s(x)$ and $t(z)$ are  non-$\infty$ products, then as products of length $3$, they must both take the value $(\un,\un)$ and $x$ and $z$ must be vertex elements or edges; in either case the product $xz$ cannot be equal to $(\un,\un)$, so the sum is $\infty$.
\end{proof}

\subsection{The structure of subdirectly irreducible models of $\Delta$}\label{subsec:si}
We now consider an arbitrary subdirectly irreducible model $S$ of $\Delta$ and show that it is isomorphic to a pargraph semiring.  This shows that $\Delta$ is a complete axiomatisation for the variety generated by pargraph semirings, and sets the stage for the finer connection between $\mathsf{RP}^+$-classes of pargraphs and varieties of generated by individual pargraph semirings.  
A few basic properties are immediately evident based on discussion so far: a subdirectly irreducible will be 4-nilpotent as a semigroup by Equation~\eqref{eq:4nil} (possibly not a proper 4-nilpotent semigroup as it might also be 3-nilpotent or even 2-nilpotent) and flat, with absorbing top element which we will denote by $\infty$.  
These properties are tacitly assumed throughout.  
It also follows that there is an element $e\neq \infty$ such that all elements except $\infty$ divide $e$ in the sense that they are involved in a product that equals $e$.  
This essentially follows from~\cite{wil} or~\cite{jac:flat} and is a property of any flat subdirectly irreducible.  
This element $e$ will be fixed throughout the argument.  
In the case of a proper 4-nilpotent subdirectly irreducible, or even a 3-nilpotent subdirectly irreducible, it will be argued that $e$ can be assumed to correspond to the element $(\un,\un)$, but in the 2-nilpotent case it is a vertex.

Consider a subdirectly irreducible model $S$ of $\Delta$.  It is convenient to first eliminate the $2$-nilpotent case.
\begin{lem}\label{lem:2nilpotent}
If $S$ is $2$-nilpotent then $S$ is isomorphic to the pargraph semiring of the single vertex graph with no edges or half edges.
\end{lem}
\begin{proof}
As all products are $\infty$ and all elements multiplicatively divide $e$, it follows that $S$ consists of $e$ and $\infty$ only; the lemma follows immediately. 
\end{proof}
We now assume that the multiplicative reduct of $S$ is a proper $4$-nilpotent semigroup, returning to the $3$-nilpotent case later.
 
It is trivial that every nilpotent semigroup is generated by its \emph{prime} elements, meaning elements that do not arise by way of any nontrivial product.
In a pargraph semiring, such elements can correspond to vertices, to left or right half edges, and to edges, and we begin by introducing notation that is designed to identify these within an arbitrary abstract subdirectly irreducible model of $\Delta$.  
A small amount of ambiguity arises in the case of prime elements that are involved only in products of length $2$, but we already expect this, as this will just correspond to the ambiguity for type (P7) elements in concrete pargraph semirings.

We will let $P_3$ denote those prime elements that are involved in a non-$\infty$ product of length $3$; 
such a product necessarily equals~$e$, because all non-$\infty$ elements divide~$e$ and a product of length more than~$3$ is always $\infty$.  
The currently prevailing assumption that $S$ is not $3$-nilpotent ensures that~$P_3$ is nonempty.  
The elements of $P_3$ will correspond to the two types (P1) and (P2) from Section~\ref{sec:pargraphsemiring}, while the non-$\infty$ products of length~2 between these elements form the type (P3) elements.  
Now let~$P_2$ denote those primes that are involved in a non-$\infty$ product of length of~$2$ but in no non-$\infty$ product of length $3$.  
As before, such a product of length $2$ must equal~$e$.  
Also, as every element divides~$e$, and~$S$ is not a null semigroup, it follows that all primes are in $P_2\cup P_3$.  
The elements in $P_2$ will be shown to correspond to the types (P4)--(P7) in Section~\ref{sec:pargraphsemiring}.

We now further refine $P_2$ and $P_3$.
For $(i,j,k)\in\{0,1\}^3\backslash\{(0,0,0)\}$ (abbreviated~$ijk$), let $P_{ijk}$ denote those elements of $P_3$ that appear in a length $3$ non-$\infty$ product in positions labelled by $1$ in $ijk$ but not in those labelled by $0$.  
Thus $a\in P_{101}$ means that $a\in P_3$ appears in the first and third positions, but not the second position, of products of length $3$.  In other words, there are $b,c,b',c'$ such that $abc=b'c'a\neq \infty$ but there is no $d,d'$ such that $dad'\neq \infty$.  
We also adopt the symbol $\largeblacksquare$ to denote either of $0$ or $1$ (as a regular expression, $\largeblacksquare$ is $0+1$), so that $P_{11\blacksquare}$ means $P_{110}\cup P_{111}$.  

We may partition $P_2$ using similar notation.  
For $(i,j)\in\{0,1\}^2\backslash\{(0,0)\}$ we let~$P_{ij}$ denote those elements of~$P_2$ that appear in non-$\infty$ positions denoted by the value~$1$ in the string~$ij$, but not in those denoted by $0$.
The sets $P_{10}$, $P_{01}$ and $P_{11}$ partition~$P_2$.

\begin{lem}\label{lem:3}
The sets $P_{11\blacksquare}$ and $P_{\blacksquare 11}$ are empty\up: within $P_3$, only $P_{100}$, $P_{101}$, $P_{010}$ and $P_{001}$ are possibly nonempty, and these partition $P_3$.
\end{lem}
\begin{proof}
This follows immediately from Law \eqref{eq:lr}.
\end{proof}
\begin{obs}\label{obs:3}
Elements of $P_{10\blacksquare}\cup P_{\blacksquare01}$ will correspond to vertex elements of type \up{(P2)}.  Elements of $P_{010}$ will correspond to edge elements \up(type \up{(P1))}.
\end{obs}
\begin{lem}\label{lem:edge}
If $b\in P_{010}$ then there are unique $a,c$ such that $abc\neq \infty$, and for these unique $a,c$ if $ab'c\neq\infty$ then $b=b'$.  In this case, $a\in P_{10\blacksquare}$ and $c\in P_{\blacksquare0 1}$.  Moreover, $bc$ is the unique solution $x$ to $ax=e$ and $ab$ is the unique solution $y$ to $yc=e$.
\end{lem}
\begin{proof}
If $abc,a'bc'\neq\infty$ then $abc=a'bc'=e$ so that the Exchange Laws (using $s'(x)=xbc'$) imply that $a=a'$ and $c=c'$: 
\[
e=abc+a'bc'=abc+a'bc'+a'bc'=abc+a'bc'+abc'=abc+(a'+a)bc'
\] 
(the penultimate equality is from the Exchange Law~\eqref{eq:exchange1}), from which it follows that $a=a'$ because $S$ is flat.  The equality $c=c'$ follows by symmetry and Exchange Law~\eqref{eq:exchange2}.  Similarly, if $ab'c=e$ also, then $e=abc+ab'c=a(b+b')c$ from which it again follows that $b=b'$.
For the moreover statement, simply observe that $\infty\neq a(bc)+ax=a(bc+x)$ implies $bc=x$ in a flat semiring, and similarly for $ab=y$ by symmetry.
\end{proof}
\begin{obs}\label{obs:edge}
Lemma~\ref{lem:edge} corroborates the interpretation from Observation~\ref{obs:3} of elements in $P_{010}$ as edge elements \up(type \up{(P1)}\up) and those of $P_{10\blacksquare}\cup P_{\blacksquare01}$ as vertex elements \up(type \up{(P2)}\up).  If $a$ and $c$ are vertices, then the element $b$ can be the thought of as the edge $(a,c)$, $bc$ as the left half edge $(a,\un)$ \up(type \up{(P3)}\up) and $ab$ as the right half edge $(\un,c)$ \up(type \up{(P3)}\up)\up: the only non-$\infty$ products $b$ is involved in are $a\cdot b$, $b\cdot c$ and $a\cdot b\cdot c$.
\end{obs}
\begin{proof}
We prove the claims, which are not all immediate from the lemma.  
If $b\cdot d$ is a non-$\infty$ product, then as all elements divide $e$ and $S$ is 4-nilpotent, we either have $bd=e$ or there is some $d'$ with $d'bd=e$ or $bdd'=e$.  
The first Length Law~\eqref{eq:len1} shows that $abc+bd=\infty$, so that $bd\neq e$.  
Lemma~\ref{lem:3} rules out $bdd'=e$, while Lemma~\ref{lem:edge} shows that $d'bd=e$ is possible only if $d'=a$ and $d=c$, as claimed.    
A dual argument applies to $d\cdot b$.  
The statements concerning half edges are the ``moreover'' statement in Lemma~\ref{lem:edge}.
\end{proof}
If $P_2$ is empty, then it is clear from Observation~\ref{obs:edge} that we have already arrived at a pargraph semiring isomorphic to $S$: the vertices are the elements of $P_{\blacksquare01}\cup P_{10\blacksquare}$ and there is an edge from $a$ to $c$ if there exists $b$ with $abc=e$.  
In general though, $P_2$ will not be empty, which will correspond to the situation where there are half edges not arising from edges.  
In the corresponding pargraph semiring, such a half-edge element will be prime and lie in $P_2$.  
Notice that if $(u,\un)$ is a left half edge, then in a pargraph semiring there is a unique $x$ such that $x\cdot (u,\un)\neq \infty$, namely $x=u$, and dually for $(\un,u)$.  
This uniqueness property is verified for $S$ in Lemma~\ref{lem:edge} in the case of half edges arising from edges, but the following lemma shows it holds for elements of $P_2$ also, though more work will subsequently be required to distinguish those elements corresponding to vertices from those corresponding to half edges in this situation.
\begin{lem}\label{lem:halfedge}
If $a\in P_2$ and $ab\neq \infty$ \up(or $ba\neq \infty$\up) then $ab=e$ \up(or $ba=e$, resp.\up) and $b$ is the unique solution $x$ to $ax\neq \infty$ \up(or $xa\neq \infty$, respectively\up).  Moreover, in this case the element~$a$ is also the unique solution $x$ to $xb\neq \infty$ \up(or $bx\neq \infty$ respectively\up).
\end{lem}
\begin{proof}
If $a\in P_2$ and $ab\neq \infty$ then $ab=e$ because all elements divide $e$ and $a$ is not involved in any non-$\infty$ product of length more than $2$. 
Then if there is $b'$ with $ab'\neq \infty$, the same conclusion leads us to $ab=ab'=e$, from which $e=e+e$ yields $a(b+b')=e$, so that $b=b'$ because $S$ is flat.  The case of $ba\neq\infty$ is by symmetry.  For the ``moreover'' statement, note that if $cb\neq \infty$ then either $cb=e$, from which $e=ab+cb=(a+c)b$ yields $a=c$, or there exists $d$ such that either $cbd$ or $dcb$ is $e$.  The option $cbd=e$ contradicts  Length Law~\eqref{eq:len1}, as $ab+cbd=\infty$.  The option $dcb=e$ implies $e=ab+dcb=(a+dc)b$, which implies $a=dc$, contradicting the fact that $a\in P_2$ is prime.
\end{proof}
Comparing with the pargraph semiring again, if $u$ is a vertex, and $(u,\un)$ a left half edge, then $(u,\un)$ might not be the only element $x$ for which $ux\neq\infty$, as $u$ might sit within an edge $(u,v)$ and $u(u,v)\neq\infty$.  But in this case $u$ is involved in a non-$\infty$ product of length $3$: the product $u(u,v)v=(\un,\un)$.  So in the case where all non-$\infty$ products involving $u$ have length at most $2$, the half edge  $(u,\un)$ is  the unique $x$ for which $ux\neq\infty$.  This and Lemma~\ref{lem:halfedge} can be summarised in the following observation.
\begin{obs}\label{obs:halfedge}
The element $a$ in the non-bracketed statements of Lemma~\ref{lem:halfedge} could be either a vertex \up(and $b$ the half edge $(a,\un)$\up) or $b$ is a vertex and $a$ is a half edge $(\un,b)$.
\end{obs}
The following lemma gives further refinement to the $P_2$ case of Lemma~\ref{lem:halfedge}.
\begin{lem}\label{lem:halfedge2}
\begin{enumerate}
\item
If $a\in P_{1\blacksquare}$ and $ab\neq \infty$, then $b\in P_{\blacksquare 1}\cup P_{100}$\up; moreover, if $b\in P_{100}$ then $a\in P_{10}$.  
\item If $a\in P_{\blacksquare 1}$ and $ba\neq \infty$, then $b\in P_{1\blacksquare}\cup P_{001}$\up; moreover, if $b\in P_{001}$ then $a\in P_{01}$.
\end{enumerate}
\end{lem}
\begin{proof}
We prove (1), with the dual case (2) following by symmetry.
Let $a\in P_{1\blacksquare}$ and $ab\neq\infty$; so $ab=e$ by Lemma~\ref{lem:halfedge}.  As $a\in P_2$, it follows that $b$ is prime.  If $b\in P_2$ then it is in $P_{\blacksquare 1}$ by definition.  
If $b\in P_3$, then the Length Law~\eqref{eq:len1} ensures that $b\notin P_{\blacksquare 1\blacksquare}$.  
If $b\in P_{\blacksquare 01}$ then there are $c,d$ with $cdb=e$, but then $e=ab+cdb=(a+cd)b$ implies that $a=cd$, which contradicts the fact that~$a$ is prime.  
Thus if $b\in P_3$ then $b\in P_{100}$.  
To see why this forces $a\in P_{10}$, consider $c,d$ for which $bcd=e$ (which exist if $b\in P_{100}$) and any $c'$.  
First observe that $c'a\in\{e,\infty\}$ because $a\in P_2$.  
Then apply the final Position Law~\eqref{eq:position} with $x=c'$, $y=a$, $z=b$ and $z'=cd$ to obtain $c'a+ab+bcd=\infty$.  
As $ab=bcd=e$ it follows that $c'a\neq e$, from which we have $c'a=\infty$.
\end{proof}
The next observation uses the notation and assumptions of Lemma~\ref{lem:halfedge2} part (1), and builds from the interpretation that is commenced in Observation~\ref{obs:halfedge}.
\begin{obs}
If $a$ is a vertex and $b$ the half edge $(a,\un)$, then $b$ is in $P_{01}$.  But if $a$ is a half edge $(\un,b)$ and $b$ a vertex, then $b$ might appear in other combinations\up; however as $a$ is prime, there can be no edge $(c,b)$, because then $c\cdot (c,b)=(\un,b)=a$, and so $b\notin P_{\blacksquare 01}$.
\end{obs}
\begin{lem}\label{lem:halfedgevertex}
If $a\in P_{11}$ and $ab\neq \infty$ and $ca\neq \infty$ then $b\in P_{01}$ and $c\in P_{10}$.
\end{lem}
\begin{proof}
Let $a\in P_{11}$ and $ab=ca=e$.  The uniqueness properties noted in Lemma~\ref{lem:halfedge} imply that all other products involving $a$ are equal to $\infty$.  Also $b\in P_{\blacksquare 1}\cup P_{100}$ and $c\in P_{1\blacksquare}\cup P_{001}$ by Lemma~\ref{lem:halfedge2}.   However $b\in P_{100}$ requires $a\in P_{10}$ which contradicts the choice of $a$, so $b\in P_{\blacksquare 1}$, and by symmetry $c\in P_{1\blacksquare}$.  If $b\in P_{1\blacksquare}$ then there is $d$ such that $ab+ca+bd=e$, but this contradicts the Position Laws~\eqref{eq:position}: in the second term $xy+yz+x'x$, assign $x=a$, $y=b$, $z=d$ and $x'=c$.  So $b\in P_{01}$.  Using the third term in the Position Law~\eqref{eq:position} similarly shows that $c\in P_{10}$. 
\end{proof}
Using the notation and assumptions of Lemma~\ref{lem:halfedgevertex} we may further tighten the previous observation.
\begin{obs}\label{obs:halfedgevertex}
The element $a\in P_{11}$ must be a vertex of type~\up{(P4)}, $c\in P_{10}$ the half edge $(\un,a)$ and $b\in P_{01}$ the half edge $(a,\un)$\up; the elements $b$ and $c$ of type~\up{(P5)}.  
By Lemma~\ref{lem:halfedge}, the only non-$\infty$ products that include $a,b,c$ \up(and any other element\up) are $ab$ and $ca$.
\end{obs}
These kinds of elements correspond to  two-way half edge configurations as shown in the left of Figure~\ref{fig:twoway}.

We need a further refinement of the sets $P_2$ and $P_3$ before we can fully reconstruct the structure of a pargraph agreeing with $S$.  
By Lemma~\ref{lem:halfedge}, if $a\in P_{10}$, then there is a unique $b$ with $ab\neq\infty$, and by Lemma~\ref{lem:halfedge2}, the element $b$ is then in $P_{11}\cup P_{01}\cup P_{100}$.  
Let $P_{10,01}$ denote those elements $a$ in $P_{10}$ for which the unique $b$ with $ab=e$ lies in $P_{01}$, and similarly define $P_{10,11}$ for those where $b\in P_{11}$, and  $P_{10,100}$ for those where $b\in P_{100}$.  
The sets $P_{01,10}, P_{01,11}$ and $P_{01,001}$ are defined dually.  There is no need for notation such as $P_{11,ijk}$ because if $a\in P_{11}$ then Lemma~\ref{lem:halfedgevertex} shows that the unique $b$ with $ab\neq \infty$ has $b\in P_{01}$ and dually for the unique $c$ with $ca\neq \infty$.

We can now summarise the observations and match the various sets with the classification (P1)--(P7) of elements within a pargraph semiring.  
\begin{itemize}
\item[(P1)] Elements of $P_{010}$ correspond to \emph{edges}.
\item[(P2)] Elements of $P_{1\blacksquare\blacksquare}\cup P_{\blacksquare\blacksquare 1}$ correspond to \emph{vertices} that lie within an edge.  
\item[(P3)] Non-$\infty$ products between (P2) elements and (P1) elements correspond to \emph{half edges} arising from edges.
\item[(P4)] Elements of $P_{11}$ correspond to \emph{vertices} not involved in any edge, but for which there is both a  left and right half edge.  There are precisely two non-$\infty$ products involving each such element, one for each of the two classes $P_{01,11}$ and $P_{10,11}$.
\item[(P5)] Elements of $P_{01,11}$ and $P_{10,11}$ correspond to \emph{half edges} (left and right, respectively) not arising from edges and whose vertex is not involved in any edge.  Each such element is involved in exactly one non-$\infty$ product, with an element of type (P4). Referring to Figure~\ref{fig:twoway}, the vertex $u$ lies in $P_{11}$, the right half edge $(\un,u)$ in $P_{10,11}$ and the left half edge $(u,\un)$ in $P_{01,11}$.
\item[(P6)] Elements of $P_{01,001}$ and $P_{10,100}$ correspond to \emph{half edges}  (left and right, respectively) not arising from edges but whose vertex is of type (P2).
\item[(P7)] elements of $P_{01,10}$ and $P_{10,01}$ correspond to isolated half edges: a half edge and its vertex, where the vertex is not involved in any other half edge or edge.
\end{itemize} 
It is now easy to construct a pargraph for which $S$ is isomorphic to $S_\mathbb{P}$, as noted in Section~\ref{sec:pargraphsemiring}, allowing for a choice in the case of  (P7).  Obviously this choice must be made consistently, in the sense that if $a\in P_{10,01}$ and $b\in P_{01,10}$ have $ab\neq\infty$ then exactly one of $a,b$ is a vertex, and the other is a half edge.  We state this as a lemma.
\begin{lem}\label{lem:proper4}
If $S$ is a proper 4-nilpotent subdirectly irreducible model of $\Delta$, then $S$ is isomorphic to a pargraph semiring of a pargraph containing an edge and no isolated vertices.  Moreover, every such pargraph semiring is a proper 4-nilpotent subdirectly irreducible model of $\Delta$.
\end{lem}

Finally, we may consider the case of a proper 3-nilpotent model of $\Delta$.  As no element is in a non-$\infty$ product of length $3$, we have only elements from the set $P_2$, and use Lemmas~\ref{lem:halfedge}, \ref{lem:halfedge2} and \ref{lem:halfedgevertex}, to arrive at the same conclusions as before for $P_{11}$, $P_{01,11}$, $P_{10,11}$ and the ambiguous pair $P_{01,10}$ and $P_{10,01}$.  Again, a pargraph may be constructed, this time a disjoint union of half edges, and two way half edge configurations in the sense of Figure~\ref{fig:twoway}.

\begin{lem}\label{lem:proper3}
If $S$ is a proper 3-nilpotent model of $\Delta$ that is subdirectly irreducible, then $S$ is isomorphic to a pargraph semiring of a pargraph with at least one half edge, but no edges and no isolated points.  Moreover, every such pargraph semiring is a proper 3-nilpotent subdirectly irreducible model of $\Delta$.
\end{lem}

Lemmas  \ref{lem:2nilpotent}, \ref{lem:proper4} and \ref{lem:proper3} show that the axiom list $\Delta$ characterises the variety generated by pargraph semirings.
\begin{thm} \label{thm:si}
The subdirectly irreducible models of $\Delta$ are, up to isomorphism, precisely the pargraph semirings of pargraphs without isolated points, or consisting of the single vertex pargraph with no edges or half edges.  
\end{thm}

\section{Varieties of pargraph semirings}\label{sec:varieties}
The following result can be considered another example of a now widely used technique for constructions relating quasivarieties of relational structures to varieties of algebras.  
The proof is essentially the same, even if this time the class operator $\mathsf{R}$ applies to structures rather than the usual operator of taking induced substructures.  
%It can also be viewed as a refinement of Theorem~\ref{thm:pargraphsemiring}, which considered the case where $\mathscr{K}$ is the class of all pargraphs.

\begin{lem}\label{lem:inrpclass}
Let $\mathscr{K}$ be a class of pargraphs and $\mathbb{P}$ be a pargraph.  If $\mathbb{P}\in \mathsf{RP}^+\mathsf{P}_{\rm u}(\mathscr{K})$ then $S_\mathbb{P}\in \mathsf{HSP}(\{S_\mathbb{Q}\mid \mathbb{Q}\in \mathscr{K}\})$.
\end{lem}
\begin{proof}
Let $\mathscr{S}$ denote $\{S_\mathbb{Q}\mid \mathbb{Q}\in \mathscr{K}\}$.
First observe the obvious fact that if $\mathbb{P}\in \mathsf{P}_{\rm u}(\mathscr{K})$ then $S_\mathbb{P}\in \mathsf{P}_{\rm u}(\mathscr{S})$.  
Then, as the $\mathsf{HSP}$-closure of $\mathscr{S}$ is closed under taking ultraproducts, it will suffice to prove the lemma when $\mathscr{K}$ is ultraproduct closed, and consider $\mathbb{P}\in \mathsf{RP}^+(\mathscr{K})$.  We let $V$ denote the vertex set of $\mathbb{P}$, $E$ the edge set and $L$ and $R$ the left and right half edges respectively.  Let  $\binom{V}{2}$ denote the set of two-element subsets of $V$.
Lemma~\ref{lem:RPpreservation} shows that $\mathbb{P}$ satisfies the separation property with respect to $\mathscr{K}$, so that  for every $\{u,v\}\in\binom{V}{2}$ there is a $\mathbb{Q}_{\{u,v\}}\in \mathscr{K}$ and a homomorphism $\phi_{\{u,v\}}:\mathbb{P}\to\mathbb{Q}_{\{u,v\}}$ with $\phi_{\{u,v\}}(u)\neq\phi_{\{u,v\}}(v)$.  
Consider the direct product $S:=\prod_{\{u,v\}\in\binom{V}{2}}S_{\mathbb{Q}_{\{u,v\}}}$, and observe that the subset $J$ consisting of all those elements containing a coordinate equal to $\infty$ is a filter with respect to the order of $+$ and an ideal with respect to the multiplication.  (In the case where $|V|=1$, we can index by a single homomorphism into a member of $\mathscr{K}$ instead.)
Thus the equivalence relation in which $J$ is the single nontrivial block is a congruence on $S$.  Let $T$ denote the corresponding quotient of $S$, denoting the block $J$ by $\infty$.  
The semiring $T$ is flat, because two non-identical tuples in $S$ must differ on some coordinate, then their sum will equal $\infty$ on that coordinate: so the sum of distinct elements always lies in $J$.  
The flat semiring $T$ is not a pargraph semiring (typically), but we show that it does contain an isomorphic copy of $S_\mathbb{P}$ as a subsemiring.

Every element $s$ of $S_\mathbb{P}$ has a natural image $\underline{s}$ in $T$.  
For the element $\infty$ it is simply the element $\infty$ in $T$.  
For a vertex $w\in V$ it is the tuple $\underline{w}$ that on each coordinate $\{u,v\}\in\binom{V}{2}$ is equal to $\phi_{u,v}(w)$.  
For a half edge element $(\un,w)$ (or $(w,\un)$) it is the tuple $\underline{(\un,w)}$ that on coordinate $\{u,v\}\in\binom{V}{2}$ is equal to $(\un,\phi_{u,v}(w))$, which exists because $\phi_{u,v}$ is a pargraph homomorphism, and so preserves half edges.  
Similarly, for an edge element $(u,v)$ it is the tuple $\underline{(u,v)}$ defined on coordinate $\{u',v'\}$ by $(\phi_{u',v'}(u),\phi_{u',v'}(v))$, which exists because homomorphisms preserve edges.  
Finally, if $e=(\un,\un)$ belongs to $S_\mathbb{P}$, put $\underline e=[(e_i)_{i\in I}]$, where $e_i=(\un,\un)$ in the $i^{\rm th}$ factor. 
Each factor has such an element because its homomorphism preserves a half-edge of $\mathbb{P}$. 
%The products $u(u,\un)=e$ and $(\un,v)v=e$ are then preserved coordinatewise, as are all products involving $e$ as a factor.
We claim this is a semiring embedding.  
Injectivity is immediate from the separation property, while the homomorphism property for $+$ follows from the fact that both $S_\mathbb{P}$ and $T$ are flat semilattices with top element $\infty$.  
For the homomorphism property for~$\cdot$, it is trivial to verify that $\infty$ is preserved as an absorbing element for both $+$ and~$\cdot$.  
Products leading to non-$\infty$ outputs are also very easily verified, as the following example demonstrates.  
If $u\cdot (u,v)=(\un,v)$ in $S_\mathbb{P}$, then as every homomorphism $\phi_{u',v'}$ preserves the edge $(u,v)$, we have that $(\phi_{u',v'}(u),\phi_{u',v'}(v))$ is an edge for every $\{u',v'\}\in \binom{V}{2}$ so that $\phi_{u',v'}(u)\cdot (\phi_{u',v'}(u),\phi_{u',v'}(v))=(\un,\phi_{u',v'}(v))$ in $S_{\mathbb{Q}_{\{u',v'\}}}$, and then $\underline{u}\cdot \underline{(u,v)}=\underline{(\un,v)}$ in $T$.  
For products giving rise to $\infty$, the homomorphism property is again easily verified for products between the ``wrong'' kinds of elements: half edges multiplied by half edges or edges, or by vertices on the wrong side and so on, all of which return $\infty$ tuple in $S_\mathbb{P}$ and in $T$.  
It is slightly less obvious for products of correctly matching types: products such as $w\cdot (u,v)$, $w\cdot (u,\un)$, $(v,u)\cdot w$ and $(\un,u)\cdot w$ where $u\neq w$.  
These all give rise to $\infty$ in $S_\mathbb{P}$ but for some $\{u',v'\}\in \binom{V}{2}$ it may be that $\phi_{\{u',v'\}}(w)=\phi_{\{u',v'\}}(u)$ and then these products may be non-$\infty$ in $S_{\mathbb{Q}_{\{u',v'\}}}$.  However this can only happen when  $\phi_{\{u',v'\}}(u)=\phi_{\{u',v'\}}(w)$, and the choice of~$\{u',v'\}=\{u,w\}\in \binom{V}{2}$ will ensure that~$\infty$ is correctly returned in~$T$ as well. 
This verifies the homomorphism property, and hence the proof.
\end{proof}

The difference between Lemma~\ref{lem:inrpclass} and other similar results (eg for graphs in~\cite{jacmck}, or hypergraphs in \cite{jac:SAT,JRZ,jaczha}) is that in other cases the encoding of relations (edges, hyperedges and so on) is determined entirely by products between elements (vertices), whereas in the pargraph semiring, the edge $(u,v)$ itself becomes a generator: 
we can drop $(u,v)$ from a pargraph semiring, and obtain the pargraph semiring for the subpargraph obtained by erasing the edge $(u,v)$.  
In contrast, the half edge $(\un,v)$ is generated from the vertex $u$ and the edge $(u,v)$, so we cannot erase the half edge $(\un,v)$ unless the edge $(u,v)$ is also deleted.  
Note that we can also drop a vertex $u$ and keep the edge element $(u,v)$ (and $(\un,v)$), however this is a not a pargraph semiring and will also not be subdirectly irreducible\footnote{This is true up to isomorphism, but as noted in Remark~\ref{rem:exception} there are  minor exceptions if isomorphism is not allowed: the two-element subsemirings, and the proper 3-nilpotent subsemiring consisting of a single edge $(u,v)$, a single vertex $v$ (or $u$) and the single half edge $(u,\un)$ (or $(\un,v)$) are examples.
These are subdirectly irreducible but are not pargraph semirings.  
Lemma~\ref{lem:2nilpotent} and Lemma~\ref{lem:proper3} show they are isomorphic to pargraph semirings.}, 
as there is no product leading from $(u,v)$ to $(\un,\un)$.

Let $\alpha$ be a clean quasiequation $\&_{1\leq i\leq n}\alpha_i\rightarrow \alpha_0$ in the language of pargraphs, where $\alpha_0$ is either empty or an equality.  
Each conjunct $\alpha_i$ in $\alpha$ is of the form either $Euv$ (an \emph{edge conjunct}) or $Lu$ or $Rv$ for variables $u,v$.  
We translate this to semirings by introducing a new variable $x_i$ for each conjunct $\alpha_i$ and writing $Euv$ as the product $ux_iv$, writing $Lu$ as $ux_i$ and $Rv$ as $x_iv$.  
These product terms will be denoted by $\bar{\alpha}_i$.  If $\alpha_0$ is empty, then we translate $\alpha$ to a semiring identity $\bar{\alpha}$ as
\[
\bar{\alpha}:=\sum_{1\leq i\leq n}\bar{\alpha}_i\approx \infty.
\]
If $\alpha_0$ is an equality $u\approx v$, then for each $i\leq n$, let $\beta_i$ denote the result of replacing any occurrences of $v$ in $\alpha_i$ by $u$.  We define
\[
\bar{\alpha}:=\sum_{1\leq i\leq n}\bar{\alpha}_i\approx \left(\sum_{1\leq i\leq n}\bar{\alpha}_i\right)+\left(\sum_{1\leq i\leq n}\bar{\beta}_i\right).
\]
\begin{lem}\label{lem:lawiff}
Let $\mathbb{P}$ be a pargraph and $\alpha=\&_{1\leq i\leq n}\alpha_i\rightarrow \alpha_0$ a clean quasiequation in the language of pargraphs with $n\geq 1$.%, with at least one edge conjunct, with each variable of $\alpha$ either appearing in at least one edge conjunct, or in both a left and right half edge conjunct.  
Then $\mathbb{P}\models\alpha$ if and only if $S_\mathbb{P}\models \bar{\alpha}$.
\end{lem}
\begin{proof}
Consider any assignment of the variables in $\bar{\alpha}$ into $S_\mathbb{P}$.
First consider the case where there is at least one edge conjunct (say, $\alpha_1$), and therefore at least one product of length $3$ in the sum.
So the value of $\sum_{1\leq i\leq n}\bar{\alpha}_i$ is either $(\un,\un)$ or $\infty$.  
If it is~$\infty$ then both sides of $\bar{\alpha}$ are equal (regardless of whether $\alpha_0$ is empty or an equality) and there is nothing further to check.  
It is easy to verify that assignments leading to the output $(\un,\un)$ are precise the homomorphisms from $\str(\&_{1\leq i\leq n}\alpha_i)$ into $\mathbb{P}$, extended to the introduced variables $x_i$ by setting $x_i$ to be the edge $(u,v)$ if $\alpha_i$ is $Euv$, to the half edge $(u,\un)$ if $\alpha_i$ is $Lu$ and to $(\un,v)$ if $\alpha_i$ is $Rv$.  
This follows almost immediately from the observation that each $\bar{\alpha}_i$ must take the value $(\un,\un)$, and the absence of isolated half edges, which ensures that every variable (meaning, vertex) $u$ in $\str(\&_{1\leq i\leq n}\alpha_i)$ is either involved in an edge, or appears in both a left and right half edge.

In the case where $\alpha_0=\varnothing$, satisfaction of $\alpha$ by $\mathbb{P}$ is equivalent to there being no such homomorphisms at all, which is equivalent to $(\un,\un)$ not being a possible output, and then to satisfaction of $\bar{\alpha}$ by $S_\mathbb{P}$.  

In the case where $\alpha_0$ is an equality $u\approx v$, then satisfaction of $\alpha$ by $\mathbb{P}$ is equivalent to every homomorphism from $\str(\&_{1\leq i\leq n}\alpha_i)$ to $\mathbb{P}$ identifying $u$ and $v$, which is equivalent to every evaluation giving $\sum_{1\leq i\leq n}\bar{\alpha}_i$ a non-$\infty$ value also giving $\sum_{1\leq i\leq n}\bar{\beta}_i$ the same value, and hence to satisfaction of $\bar{\alpha}$ again.
To see this last equivalence, consider an evaluation for which the premise sum has value $e$. 
If the evaluation separates $u$ from $v$, choose a premise atom $\alpha_i$ containing $v$, which exists by cleanness. 
The substitution replaces at least one endpoint in $\bar{\beta}_i$, while the auxiliary variable $x_i$ still records the original edge or half-edge. 
The new endpoint therefore fails to match, so $\bar{\beta}_i$ has value $\infty$, as then does the entire added sum. 
If the evaluation identifies $u$ and $v$, all summand values are unchanged.

Finally, 
if the premise has no edge conjunct, cleanness gives both $Lx$ and $Rx$ for every variable~$x$. 
Then if $xy+zx\neq \infty$ it follows that both $xy$ and $zx$ then have the same non-$\infty$ value, which cannot be a half-edge. 
 Thus $xy=zx=e$ which in turn forces $x$ to be a vertex, thereby giving the desired homomorphisms from $\str(\&_{1\leq i\leq n}\alpha_i)$ into~$\mathbb{P}$.
\end{proof}

Recall that $\mathbb{P}^\circ$ is the pargraph obtained from $\mathbb{P}$ by deleting all isolated points and isolated half-edge components.
\begin{lem}\label{lem:rebuild}
Let $\mathbb{P}$ be a pargraph such that $\mathbb{P}^\circ$ is nonempty and let $\mathscr{V}$ be a variety in the same signature.
If $S_{\mathbb{P}^\circ}\in\mathscr{V}$ then  $S_\mathbb{P}\in\mathscr{V}$.
\end{lem}
\begin{proof}
As $\mathbb{P}^\circ$ is nonempty it must contain either a full edge or a vertex in both a left and right half edge.  In either case, there is at least one left half edge $\ell=(u,\un)$ and at least one right half edge  $r=(\un,v)$.
Then in $S_{\mathbb{P}^\circ}$, we have $u\ell=rv=(\un,\un)=:e$. 
Now take the quotient $T$ of $S_{\mathbb{P}^\circ}^2$ obtained by collapsing all tuples with an $\infty$ coordinate.  
Take the subsemiring $S$ of $T$ consisting of the diagonal elements $(x,x)$ for $x\in S_{\mathbb{P}^\circ}$ along with $a:=(u,r)$ and $b:=(\ell,v)$.
Then $ab=(e,e)$, but every other product involving $a$ or $b$ is easily seen to equal $\infty$ in $S$. 
So the elements $a,b$ are elements of type (P7), corresponding ambiguously to isolated left or right half edges and their associated vertex.
That is, $S$ is the pargraph semiring of $\mathbb{P}^\circ$ with an isolated left or right half edge adjoined (either case produces the same semiring).
This may be repeated to add any finite number of left or right half edges (or using a direct limit if infinitely many are required); subpargraphs of this can also be taken to replace isolated half edges with isolated points.  The pargraph $\mathbb{P}$ can be obtained from $\mathbb{P}^\circ$ in this way, showing that 
$S_\mathbb{P}\in\mathscr{V}$.
\end{proof}

We may now give a precise capturing of the comparison between $\mathsf{RP}^+\mathsf P_{\rm u}$-classes of pargraphs and varieties generated by pargraph semirings.
\begin{lem}\label{lem:reducedpargraph}
Let $\mathscr{K}$ be a nonempty class of paragraphs. If
$\mathbb{P}^\circ$ is nonempty, then
\[
S_\mathbb{P}\in \mathsf{HSP}\{S_{\mathbb{D}}\mid\mathbb{D}\in\mathscr{K}\}\quad\Longleftrightarrow\quad \mathbb{P}^\circ\in\mathsf{RP}^+\mathsf P_{\rm u}(\mathscr{K}).
\]
\end{lem}
\begin{proof}
Let $\mathscr{V}:=\mathsf{HSP}\{S_{\mathbb{D}}\mid \mathbb{D}\in\mathscr{K}\}$ and $\mathscr{C}:=\mathsf{RP}^+\mathsf P_{\rm u}(\mathscr{K})$.

Suppose first that $\mathbb{P}^\circ\notin\mathscr{C}$; we find a clean obstruction.
Select a finite obstructing subpargraph $\mathbb{Q}_0$ of $\mathbb{P}^\circ$, then expand it within $\mathbb{P}^\circ$ as follows.  
Any vertex $v$ that is neither contained in a full edge, nor has both left and right half edges in $\mathbb{Q}_0$ must sit within a full edge of  $\mathbb{P}^\circ$ or have both $Lv$ and $Rv$ in $\mathbb{P}^\circ$: 
otherwise, it would be an isolated point or isolated half edge, which do not exist in $\mathbb{P}^\circ$.  
For each such vertex, extend $\mathbb{Q}_0$ by including a representative edge involving $v$ from $\mathbb{P}^\circ$, or the left and right half edges, as appropriate.  
The resulting pargraph, $\mathbb{Q}$, obstructs $\mathbb{P}^\circ$ and each of its vertices lies in a full edge or carries both half-edges. 
Thus its positive diagram is the premise of a clean quasiequation $\alpha$ that holds throughout $\mathscr K$ and fails under the inclusion of $\mathbb{Q}$ into $\mathbb{P}^\circ$. 
By Lemma~\ref{lem:lawiff}, $\bar\alpha$ holds in $\mathscr{V}$ and fails in $S_{\mathbb{P}^\circ}$ and hence in $S_\mathbb{P}$. 
So $S_\mathbb{P}\notin\mathscr V$.

Conversely, if $\mathbb{P}^\circ\in\mathscr{C}$, then $S_{\mathbb{P}^\circ}\in\mathscr{V}$ by Lemma~\ref{lem:inrpclass}. 
Hence $S_\mathbb{P}\in\mathscr{V}$ by Lemma~\ref{lem:rebuild}.
\end{proof}

\begin{lem}\label{lem:Pnotin}
Let $\mathscr{K}$ be a nonempty class of pargraphs, with each $\mathbb{D}\in\mathscr{K}$ satisfying $|L_{\mathbb{D}}|,|R_{\mathbb{D}}|\geq 2$.  
Let $\mathscr{S}_\mathscr{K}$ be the corresponding class of pargraph semirings $\{S_\mathbb{D}\mid \mathbb{D}\in\mathscr{K}\}$.
If $\mathbb{P}\notin\mathsf{RP}^+\mathsf{P}_{\rm u}(\mathscr{K})$, then $S_\mathbb{P}\notin\mathsf{HSP}(\mathscr{S}_\mathscr{K})$.
\end{lem}
\begin{proof}
Suppose that $\mathbb{P}\notin\mathsf{RP}^+\mathsf{P}_{\rm u}(\mathscr K)$.
By Lemma~\ref{lem:noisolated}, $\mathbb{P}$ has a nonempty finite obstructing subpargraph $\mathbb{Q}$ with no isolated points or isolated half-edges. Every vertex of $\mathbb{Q}$ lies in a full edge or carries both half-edges, so $\mathbb{Q}$ is a subpargraph of $\mathbb{P}^\circ$.
Hence $\mathbb{P}^\circ$ is nonempty and lies outside $\mathsf{RP}^+\mathsf{P}_{\rm u}(\mathscr{K})$.
Lemma~\ref{lem:reducedpargraph} now gives $S_\mathbb{P}\notin\mathsf{HSP}(\mathscr S_{\mathscr{K}})$.
\end{proof}
Lemma~\ref{lem:Pnotin} provides a converse to Lemma~\ref{lem:inrpclass}, subject to the assumptions on $L$ and $R$.

%%%
%%%
\begin{lem}\label{lem:finitebasistransfer}
Let $\mathscr{K}$ be a $\mathsf{RP}^+\mathsf P_{\rm u}$-closed
class of pargraphs, and let $\mathscr{V}:=\mathsf{HSP}\{S_\mathbb{P}\mid\mathbb{P}\in\mathscr{K}\}$.
Then $\mathscr{K}$ is finitely axiomatisable by quasiequations with empty or equality conclusions if and only if $\mathscr{V}$ is finitely based.
\end{lem}
\begin{proof}
If $\mathscr{K}$ is empty then $\mathscr{V}$ is the trivial variety, so we now assume that $\mathscr{K}$ is not empty.

Suppose first that $\mathscr{K}$ is finitely axiomatisable, and let $k$ bound the sizes of its critical obstructions.  We collect together identities of $\mathscr{V}$ to precisely capture its subdirectly irreducibles.
First we consider obstructions that have no isolated points or isolated half edges.
For each nonempty obstruction on at most $2k$ vertices with no isolated points or isolated half-edges, choose a clean quasiequation $\alpha$ with its positive diagram as premise that holds in $\mathscr{K}$ and fails on the obstruction.  
The identity $\overline{\alpha}$ holds in $\mathscr{V}$ by Lemma~\ref{lem:lawiff}, and up to the names of variables, there are only finitely many such laws.

Let $\mathbb{P}$ be a pargraph for which $\mathbb{P}^\circ$ is nonempty.
If $\mathbb{P}^\circ$ is outside of $\mathscr{K}$, then it contains a subpargraph obstruction $\mathbb{Q}_0$ on at most $k$ vertices.
In $\mathbb{P}^\circ$, all vertices are either sitting within an edge, or within both a left and right half edge.  
The obstruction $\mathbb{Q}_0$ may be expanded within $\mathbb{P}^\circ$ by including an additional edge or pair of left and right half edges to any such vertices that are missing them; let this obstruction be called $\mathbb{Q}$ and observe that it has at most $2k$ vertices (as an upper bound, the worst case is if we added a leaf to every vertex).
Then the positive diagram of $\mathbb{Q}$ produces a clean quasiequation $\alpha$ for which $\overline{\alpha}$  fails on  $S_\mathbb{P}$ by Lemma~\ref{lem:lawiff}. 
Conversely, if $\mathbb{P}^\circ$ belongs to $\mathscr{K}$, then $S_\mathbb{P}\in\mathscr{V}$ by Lemma~\ref{lem:reducedpargraph}.

Now consider the case that  $\mathbb{P}^\circ$ is empty, which occurs if $\mathbb{P}$ is a disjoint union of isolated points and isolated half edges. 
Up to subdirect decomposition of $S_\mathbb{P}$, the corresponding semirings are a combination of the two-element null semiring and the semirings $M_\lambda$ of $\lambda\geq 1$ isolated half-edge components; up to variety equivalence, it suffices to consider $\lambda=1$ or $\lambda=2$ (the underlying pargraph in the $\lambda>2$ case satisfies the separation condition for the $\lambda=2$ case, so Lemma~\ref{lem:inrpclass} applies).
The null semiring belongs to every nontrivial $\mathscr{V}$. 
If $M_1\notin\mathscr{V}$, then $\mathscr{V}$ satisfies $xy\approx\infty$.
If $M_1\in\mathscr{V}$ but $M_2\notin\mathscr{V}$, then every $S_\mathbb{D}$ for $\mathbb{D}\in\mathscr{K}$ has at most one non-$\infty$ product, which can be expressed by the law $xy+zt\approx xy+zt+xt$.

Together with $\Delta$, the identities collected allow precisely the subdirectly irreducible members of $\mathscr{V}$, by Theorem~\ref{thm:si} and therefore form a finite basis for $\mathscr{V}$.

Now assume that $\mathscr V$ has a finite basis whose identities use at most $m$ variables, and let $\mathbb{P}\notin\mathscr{K}$. 
Write $\mathbb{A}:=\mathbb{P}^\circ$.
We show that $\mathbb{P}$ has an obstructing subpargraph on at most $\max\{2m,6\}$ vertices.

If $\mathbb{A}$ is nonempty and outside $\mathscr{K}$, then $S_{\mathbb{A}}\notin\mathscr{V}$ by Lemma~\ref{lem:reducedpargraph}. 
So $S_{\mathbb{A}}$ fails one of the basis identities under some evaluation of the at most $m$ variables.  
Each variable is mapped to either a vertex, an edge, a half edge, the element $(\un,\un)$ or $\infty$.  
Let $\mathbb{B}$ be a subpargraph of $\mathbb{A}$ containing just enough vertices, edges and half edges to cover all of the components used in the evaluation; in the case of $(\un,\un)$ we can select any vertex and an associated half edge, while no vertices are required for the $\infty$ case.
In the worst case we must include two vertices (in the case that a variable is evaluated as an edge $(u,v)$) for each variable, so that $\mathbb{B}$ can be chosen to have at most $2m$ vertices.  
Then $S_\mathbb{B}$ is a subsemiring of $S_\mathbb{A}$ containing the same failing evaluation, so $\mathbb{B}$ is outside $\mathscr{K}$ by Lemma~\ref{lem:inrpclass}.

In the case that $\mathbb{A}$ is empty, the pargraph $\mathbb{P}$ is a disjoint union of isolated vertices and isolated half edges. 
Let $\mathbb{B}$ be a subpargraph of $\mathbb{P}$ that includes up to two of each type (or less if they do not appear in $\mathbb{P}$ so that $\mathbb{B}$ has at most $6$ vertices).
As~$\mathbb{P}$ can be separated by retractions onto~$\mathbb{B}$, it follows that we have an obstruction for~$\mathbb{P}$ on at most $6$ vertices in this case.

Finally, suppose that $\mathbb{A}$ is nonempty but lies in $\mathscr{K}$.  
Now $\mathbb{P}$ can be obtained from $\mathbb{A}$ by adding isolated half edges and isolated points.  
Because $\mathbb{A}$ is nonempty, it contains at least a left and right half edge, so we need to add at most one of each of these isolated components to create an obstruction for $\mathbb{P}$ from $\mathbb{A}$: $\mathbb{P}$ can be separated by retractions onto such a subpargraph (fixing the subpargraph $\mathbb{A}$).
Moreover $\mathbb{P}$ satisfies the separation property with respect to just the family of one-point extensions of $\mathbb{A}$: adding an individual isolated point, or adding an individual left half edge, or adding an individual right half edge, as appropriate (it may be that $\mathbb{P}$ has only some of these additional vertices).  
Let $\mathbb{A}_1$ be the result of adding a single isolated vertex, $\mathbb{A}_2$ and $\mathbb{A}_3$ the result of adding an isolated left half edge and right half edge respectively. 
Not all of these need be subpargraphs of $\mathbb{P}$ (for example, if $\mathbb{P}$ only included isolated vertices beyond $\mathbb{A}$), but $\mathbb{P}$ can be separated into the subfamily of those that are: to separate a vertex in an isolated feature, map it to the appropriate isolated vertex or half edge of $\mathbb{A}_i$, and all other isolated components of $\mathbb{P}$ into  $\mathbb{A}$ as a subpargraph of $\mathbb{A}_i$.
%(We never need all three of $\mathbb{A}_1,\mathbb{A}_2,\mathbb{A}_3$ because $\mathbb{A}_1$ can be separated into $\{\mathbb{A}_2,\mathbb{A}_3\}$.)

We show that if $\mathbb{A}_i$ is an obstruction, then there is a subpargraph on at most $3$ vertices that is an obstruction; this is similar to the situation encountered in the proof of Lemma~\ref{lem:HFB}.
Consider the case of $\mathbb{A}_2$:  adding an isolated left half edge at some new vertex $p$.  
If $\mathbb{A}_2$ is an obstruction then it follows that $\mathbb{A}_2$ is not in the $\mathsf{RP}^+$-class of $\mathbb{A}$ (as $\mathbb{A}\in\mathscr{K}$), so by Lemma~\ref{lem:noloosehalfedge}, we must have that $\mathbb{A}$ has at most one left half edge.  
Because $\mathbb{A}$ has no isolated half edges or points but is nonempty, it must have precisely one left half edge, at vertex $u$, say. 
If there are no full edges in $\mathbb{A}$ then it must consist of $u$ alone (it has exactly one left half edge and no isolated half edges), and so the obstruction $\mathbb{A}_2$ has two vertices.
If $\mathbb{A}$ contains full edges, then all must leave $u$, and there are no isolated vertices with left and right half edges (as $\mathbb{A}$ contains only one left half edge).  
Let $(u,v)$ be one of these edges (possibly $u=v$), and consider the subpargraph $\mathbb{B}_2$ of $\mathbb{A}_2$ on the vertices $\{u,v,p\}$.
Now, $\mathbb{A}_2$ can be separated into $\{\mathbb{A},\mathbb{B}_2\}$, so the assumption that $\mathbb{A}_2$ is an obstruction and $\mathbb{A}$ is not, implies that $\mathbb{B}_2$ is an obstruction for $\mathbb{A}_2$ on at most 3 elements, and then for $\mathbb{P}$.
The case of $\mathbb{A}_3$ is by symmetry, while the case of $\mathbb{A}_1$ is very similar, but uses Lemma~\ref{lem:noloosepoint} instead: the pargraph $\mathbb{A}$ must contain just a single point.
In each of the three cases $\mathbb{A}_1$, $\mathbb{A}_2$, $\mathbb{A}_3$, we find an obstruction of size at most $3$, which is within the claimed bound $\max\{2m,6\}$.
\end{proof}

\begin{lem}\label{lem:U2var}
 The variety of pargraph semirings, definable by the equations $\Delta$, is equal to $\mathsf{HSP}(S_{\mathbb{U}_2})$.
\end{lem}
\begin{proof}
The semiring $S_{\mathbb{U}_2}$ satisfies $\Delta$ by Lemma~\ref{lem:pargraphDelta}, so $\mathsf{HSP}(S_{\mathbb{U}_2})$ is contained in the variety defined by $\Delta$.  Now let ${\bf A}$ be a model of $\Delta$.
By Theorem~\ref{thm:si}, every subdirectly irreducible quotient of ${\bf A}$ is (isomorphic to) a pargraph semiring.  
Every pargraph $\mathbb{P}$ lies in $\mathsf{RP}^+(\mathbb{U}_2)$ because every map from $\mathbb{P}$ into $\mathbb{U}_2$ is a homomorphism, showing that the separation condition holds for membership in $\mathsf{RP}^+(\mathbb{U}_2)$ (Lemma~\ref{lem:RPpreservation}).  Then by Lemma~\ref{lem:inrpclass}, every pargraph semiring $S_\mathbb{P}$ lies in $\mathsf{HSP}(S_{\mathbb{U}_2})$.  Because $\mathsf{HSP}(S_{\mathbb{U}_2})$ is closed under subdirect products, it follows that ${\bf A}\in \mathsf{HSP}(S_{\mathbb{U}_2})$.
\end{proof}

The restriction $|L_\mathbb{P}|,|R_\mathbb{P}|\geq 2$ in the following lemma is included for simplicity, as failures of this are nearly degenerate cases for which the result can be achieved directly.
\begin{lem}\label{lem:hardnesstranslation}
Let $\mathbb{P}$ be a finite pargraph with $|L_\mathbb{P}|,|R_\mathbb{P}|\geq 2$.
The membership problem for finite pargraphs in $\mathsf{RP}^+(\mathbb{P})$ and the membership problem for finite
algebras in $\mathsf{HSP}(S_\mathbb{P})$ reduce to each other by logspace Turing reductions.
\end{lem}
\begin{proof}
This is very similar to the approach taken in \cite[\S7]{hamjac2} where a full treatment can be found (we are here using \cite[Proposition~3.8]{hamjac2} specifically, but in a proof very similar to that of \cite[Theorem~7.1]{hamjac2}).

The semiring $S_{\mathbb{U}_2}$ is division ordered, in the sense of Jackson and Trotta~\cite{jactro1}; this is just the obvious generalisation of $\mathscr{J}$-triviality in semigroups.  
It follows  by \cite[Theorem~7.3]{jactro1} that all members of the the variety it generates are division ordered (this is also easy to prove directly).
By Lemma~\ref{lem:U2var}, $\mathsf{HSP}(S_{\mathbb{U}_2})$ is the variety generated by the class of all pargraph semirings.
It moreover has the \emph{term finite principal congruence} property, in the sense of Clark et al.~\cite{CDFJ}: this is observed for rings in \cite[Example~5.7]{CDFJ}, but the same terms, excluding the one for subtraction, apply for semirings.  
Then \cite[Proposition~3.8]{hamjac2} shows that there is a first order formula $\pi_{x,y}(u,v)$ (in the language of semirings), such that in any model ${\bf A}$ of $\Delta$ and for every $a\neq b$ in $A$ the set $\theta_{a,b}:=\{(c,d)\mid{\bf A}\models\pi_{a,b}(c,d)\}$ is a congruence on ${\bf A}$ that is maximal with respect to separating $a$ from $b$.
In other words, ${\bf A}/{\theta_{a,b}}$ is a pargraph semiring, and a complete subdirect decomposition of ${\bf A}$ may be achieved by ranging over all pairs $a,b$.

We are interested in the computational problem of membership, so consider the case of finite ${\bf A}$, given by its multiplication and addition tables.  
First verify that ${\bf A}\models \Delta$; if not it can be rejected.  
Otherwise, the quotients ${\bf A}/{\theta_{a,b}}$ can be constructed as first order queries once given some arbitrary total order $<$ on the elements of ${\bf A}$ to select $<$-minimum representatives from each class: lexicographic order on the element names is an example of such an order.  
These first order queries can be constructed in logspace.  
As each is a pargraph semiring by Theorem~\ref{thm:si}, the first order definable sets in conditions (P1)--(P7) can be used to construct a pargraph corresponding to each one, also as a first order query (hence in logspace).  
Then by applying Lemmas \ref{lem:inrpclass} and \ref{lem:Pnotin}, we have that ${\bf A}\in \mathsf{HSP}(S_\mathbb{P})$ if and only if each of the logspace constructible pargraphs is in $\mathsf{RP}^+(\mathbb{P})$.

Conversely, given a finite pargraph $\mathbb{Q}$ we can construct $S_\mathbb{Q}$ as a first order query and $\mathbb{Q}\in\mathsf{RP}^+(\mathbb{P})$ if and only if $S_\mathbb{Q}\in \mathsf{HSP}(S_\mathbb{P})$, again by Lemmas \ref{lem:inrpclass} and \ref{lem:Pnotin}.
\end{proof}
We can complete the two flagship results of the paper.
\begin{thm}\label{thm:flagship}
\begin{enumerate}
\item Given a finite pargraph $\mathbb{P}$, it is \texttt{NP}-hard to determine if the pargraph semiring $S_\mathbb{P}$ has a finite identity basis.
\item If $\texttt{C}$ is a complexity class closed under logspace Turing reductions for which it is \texttt{NP}-hard to determine if $\CSP(\mathbb{D})$ is solvable in $\texttt{C}$ for finite digraphs~$\mathbb{D}$, then it is \texttt{NP}-hard to determine, given a finite pargraph $\mathbb{P}$, whether the membership problem for finite algebras in $\mathsf{HSP}(S_\mathbb{P})$ is solvable in $\texttt{C}$.
\end{enumerate}
\end{thm}
\begin{proof}
Theorem~\ref{thm:mainpargraph} shows the hardness of the corresponding problems for $\mathsf{RP}^+(\mathbb{P})$, for pargraphs satisfying $|L_\mathbb{P}|,|R_\mathbb{P}|\geq 2$ and  $|L_\mathbb{P}\cap R_\mathbb{P}|\geq 2$. 
Part (2) of the result now follows immediately from Lemma~\ref{lem:hardnesstranslation}.

For part~(1), put
$\mathscr{K}:=\mathsf{RP}^+\mathsf{P}_{\rm u}(\mathbb{P})$.
By Lemma~\ref{lem:inrpclass}, the semirings associated with members of $\mathscr{K}$ generate $\mathsf{HSP}(S_\mathbb{P})$.
Thus Lemma~\ref{lem:finitebasistransfer} shows that $S_\mathbb{P}$ is finitely based if and only if
$\mathscr{K}$ is finitely axiomatisable. 
Since $S_\mathbb{P}$ can be constructed from $\mathbb{P}$ in logspace, the result
follows from Theorem~\ref{thm:mainpargraph}(1).
\end{proof}
\begin{remark}
In the proof of Theorem~\ref{thm:flagship}(2), the well-known polynomial time subdirect decomposition of algebras given in~\cite{DDK} can be used in place of Lemma~\ref{lem:hardnesstranslation} only when $\texttt{C}$ is closed under polynomial time Turing reductions.  This excludes the possibility of $\texttt{C}$ being a proper subclass of $\texttt{P}$.  But Lemma~\ref{lem:hardnesstranslation} provides corresponding hardness results for complexity classes within \texttt{P}, provided that these are established for pargraphs.  
%A variant of part (1) of the theorem can be viewed as an example of this\up: the lemma shows that detecting first definability amongst finite algebras is \texttt{NP}-hard, because this is a hardness result established by \cite{ats,LLT} for digraphs, and then for pargraphs by Theorem~\ref{thm:hardness}.
\end{remark}

%%%
%%%
\section{The lattice of subvarieties}\label{sec:subvarieties}
The role of isolated half edges creates some blemishes to the translation of pargraph $\mathsf{RP}^+\mathsf{P}_u$-classes to varieties of pargraph semirings, once the $\mathsf{RP}^+\mathsf{P}_u$-classes fall below the assumptions on the cardinality of the $L$ and $R$ relations.  
While these are mostly quite simple pargraphs (see Lemma~\ref{lem:HFB} for example), there are collapses, as detailed by Lemmas~\ref{lem:rebuild} and~\ref{lem:reducedpargraph}.
The following proposition captures some of the relationship.
\begin{pro}\label{pro:subvarietylattice}
For each $\mathsf{RP}^+\mathsf P_{\rm u}$-closed class $\mathscr{K}$ of pargraphs, put
\[
F(\mathscr{K})
  =\mathsf{HSP}\{S_\mathbb{P}\mid\mathbb{P}\in\mathscr{K}\}.
\]
For each subvariety $\mathscr{V}$ of the variety defined by $\Delta$, put
\[
G(\mathscr{V})=\{\mathbb{P}\mid S_\mathbb{P}\in\mathscr{V}\}.
\]
Then $G$ is an order-isomorphism from the subvariety lattice of the variety defined by $\Delta$ onto the classes fixed by $G\circ F$, ordered by inclusion. 
For each $\mathscr{K}$, the class $G(F(\mathscr{K}))$ is the largest class generating the same semiring variety as $\mathscr{K}$.

In particular, if $\mathscr{K}$ has a nonempty generating class
$\mathscr{C}$ satisfying $|L_\mathbb{Q}|,|R_\mathbb{Q}|\geq 2$
for every $\mathbb{Q}\in\mathscr{C}$, then $G(F(\mathscr{K}))=\mathscr{K}$.
\end{pro}
\begin{proof}
Every pargraph semiring satisfies $\Delta$, and Lemma~\ref{lem:inrpclass} shows that $G(\mathscr{V})$ is
$\mathsf{RP}^+\mathsf P_{\rm u}$-closed.
By Theorem~\ref{thm:si}, every subdirectly irreducible member of $\mathscr V$ is isomorphic to a pargraph semiring.
Hence $F(G(\mathscr V))=\mathscr V$.

Both maps are order-preserving, so $G$ is an order-isomorphism onto its image, which consists precisely of the fixed points
of $G\circ F$. 
If $F(\mathscr{K}')=F(\mathscr{K})$, then $\mathscr{K}'\subseteq G(F(\mathscr{K}))$. Also, $F(G(F(\mathscr{K})))=F(\mathscr{K})$, giving the largest-class claim.

Finally, if $\mathscr{K}=\mathsf{RP}^+\mathsf P_{\rm u}(\mathscr{C})$, then
Lemma~\ref{lem:inrpclass} gives $F(\mathscr{K})=\mathsf{HSP}\{S_\mathbb{Q}\mid\mathbb{Q}\in\mathscr{C}\}$.
Under the bounds on $|L|$ and $|R|$ on the generators, Lemma~\ref{lem:Pnotin} then gives $G(F(\mathscr{K}))=\mathscr{K}$.
\end{proof}

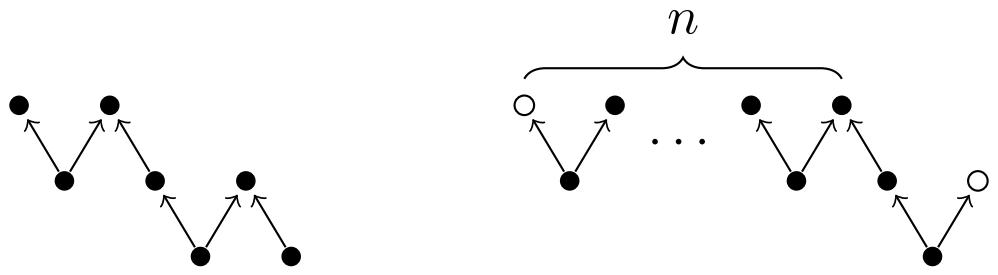
\begin{figure}
\begin{tikzpicture}[
  x=3mm, y=5mm,
  vertex/.style={circle, fill, inner sep=1.3pt}
]
  \foreach \i/\h in {0/2,1/1,2/2,3/1,4/0,5/1,6/0}
    \node[vertex] (v\i) at (\i,\h) {};

  \foreach \s/\t in {1/0,1/2,3/2,4/3,4/5,6/5}
    \draw[->, shorten >=1pt] (v\s) -- (v\t);
\end{tikzpicture}\qquad\qquad
\begin{tikzpicture}[
  x=3mm, y=5mm,
  vertex/.style={circle, fill, inner sep=1.3pt},
  arc/.style={->, shorten >=1pt},
hollow/.style={vertex, draw, fill=none}
]
 \foreach \i/\h in {1/1,2/2,5/2,6/1,7/2,8/1,9/0}
  \node[vertex] (v\i) at (\i,\h) {};

\node[hollow] (v0)  at (0,2) {};
\node[hollow] (v10) at (10,1) {};

  \node at (3.5,1.5) {$\cdots$};

  \foreach \s/\t in {1/0,1/2,6/5,6/7,8/7,9/8,9/10}
    \draw[arc] (v\s) -- (v\t);

  \draw[decorate, decoration={brace, amplitude=4pt}]
    (0,2.35) -- (7,2.35) node[midway, above=5pt] {$n$};
\end{tikzpicture}
\caption{A pargraph $\mathbb{T}$ generating a nonfinitely axiomatisable $\mathsf{RP}^+$-class (left), with an unbounded family of critical obstructions shown on the right: glue together the hollow vertices.}\label{fig:trotta}
\end{figure}

Recall that a \emph{limit variety} is a variety that is not finitely based, but whose proper subvarieties are finitely based.  
Define a \emph{limit $\mathsf{RP}^+\mathsf{P}_u$-class} to be a $\mathsf{RP}^+\mathsf{P}_u$-class that is not finitely axiomatisable by quasiequations (with empty or equality conclusions), but for which all proper sub-$\mathsf{RP}^+\mathsf{P}_u$-classes are finitely axiomatisable.
The original purpose of the pargraph semiring construction was to translate analogous limit-like notions of digraph quasivarieties to limit varieties of additively idempotent semirings, after the initial results \cite{JRZ,RJZL}.  
The necessary encoding of digraphs into semirings then led to $\mathsf{RP}^+\mathsf{P}_u$-classes and the pargraph notion.
The main results of this paper overtook the author's interest in finding new limit varieties, and since then a great many other limit varieties of additively idempotent semirings have been announced.  
The original general approach is given in the next theorem, which no doubt can be used to create many more, and which likely a single AI prompt would generate.
%Nevertheless, there are many examples of limit $\mathsf{RP}^+\mathsf{P}_u$-classes of pargraphs, which then give new limit varieties of semirings. 
\begin{thm}\label{thm:limit}
If $\mathbb{P}$ generates a limit $\mathsf{RP}^+\mathsf{P}_u$-class, then $S_\mathbb{P}$ generates a limit variety.
\end{thm}
\begin{proof}
Let $\mathbb{P}$ generate a limit $\mathsf{RP}^+\mathsf{P}_u$-class.
It follows from Lemma~\ref{lem:HFB} that $|L_\mathbb{P}|,|R_\mathbb{P}\geq 2$. 
Put $\mathscr{K}:=\mathsf{RP}^+\mathsf{P}_u(\mathbb{P})$.
Then Proposition~\ref{pro:subvarietylattice} gives $G(F(\mathscr{K}))=\mathscr{K}$ and $F(\mathscr{K})=\mathsf{HSP}(S_\mathbb{P})$.
By Lemma~\ref{lem:finitebasistransfer}, $\mathsf{HSP}(S_\mathbb{P})$ is not finitely based. 
If $\mathscr{V}$ is a proper subvariety, then $G(\mathscr{V})$ is a proper closed subclass of $\mathscr{K}$, so it is finitely axiomatisable because $\mathscr{K}$ is a $\mathsf{RP}^+\mathsf{P}_u$-class. 
Another application of Lemma~\ref{lem:finitebasistransfer} then shows that $\mathscr{V}=F(G(\mathscr{V}))$ is finitely based. 
\end{proof}
The initial example that the author originally had mind is the oriented path digraph denoted $\mathbb{T}$ at the left of Figure~\ref{fig:trotta}, but the constructions required to implement the encoding led to the main results of the paper, which overshadowed the original purpose.
Nevertheless, limit varieties remain of interest.  The digraph $\mathbb{T}$ can be easily seen to generate a non-finitely axiomatisable $\mathsf{RP}^+$-class using the family of obstructions on the right of the figure; both $\mathbb{T}$ and the obstructions can also be treated as total pargraphs to the same effect. 
(This example is based on a very similar quasivariety example due to Belinda Trotta in her PhD thesis~\cite{tro:PhD}, using the same obstructions.  
Trotta's example extends the left and right end of the path of~$\mathbb{T}$ by one further step of zigzag: a vertex with a single edge pointing to the leftmost vertex of~$\mathbb{T}$ and a vertex with a single edge pointed from the rightmost vertex of~$\mathbb{T}$, which is necessary for the extra separation condition required to generate the same class using induced subgraphs rather than the stronger~$\mathsf{R}$ operator.)
The obstructions on the right side of Figure~\ref{fig:trotta} admit no homomorphisms into $\mathbb{T}$ but all proper subpargraphs of them are easily verified to satisfy the separation condition with respect to $\mathbb{T}$, so they are critical obstructions of unbounded size.
It follows that the example generates a not finitely axiomatisable $\mathsf{RP}^+$-class, and it is easy to sketch a proof that in the digraph setting, all proper sub-$\mathsf{RP}^+$-classes are finitely axiomatisable.  
The author confidently speculates this is true as a pargraph also, but leaves the fuller exploration of limit varieties generated by pargraph semirings to other work.

\section*{Statement on the use of generative AI}
The results of this paper were produced primarily during Melbourne's extended Covid lockdowns in 2021, compiled in early draft during 2022, with notation and presentation adjustments leading to a tighter draft manuscript in 2024 from where it further lingered in near final form until 2026.  
After further tightening, ChatGPT~Sol~6.2 was used to generate a detailed referee report on the author's original contributions, which the author then managed in a similar way to that of a typical referee report.
A critical correction provided by Sol was that the original statement of Theorem~\ref{thm:flagship}(2) over-stated the scope of~\cite[Lemma~6.6]{chelar}, and provided, without request, an enhanced version of \cite[Lemma~6.6]{chelar} that would work in place.  
The current statement of Theorem~\ref{thm:flagship}(2) avoids direct use of the result, beyond the comments in Remark~\ref{rem:ChenLarose}, which alludes to the fix that Sol suggested; the simple construction will be provided elsewhere.  
The review also provided corroboration of the conjectured limit property for the pargraph $\mathbb{T}$ at the end of the paper, with a short proof, as well as other examples, but the intent of this paper is to keep to the original results of the author.
All writing and results are due to the author, subject to the suggested corrections.
\bibliographystyle{amsplain}

%%%%%%%%%%%%%%%%%%%%%%%%%%%%%%%%%%%%%%%%%%%%%%%%%%%%%%%%%%%%%%%%%%
%%%%%%%%%%%%%%%%%%%%%%%%%%%%%%%%%%%%%%%%%%%%%%%%%%%%%%%%%%%%%%%%%%
\end{document}